\documentclass[11pt,reqno,letterpaper]{amsart}
\usepackage[letterpaper,margin=1in]{geometry}
\usepackage{tikz}
\usepackage[T1]{fontenc}
\usepackage[utf8]{inputenc}
\usepackage{lmodern}
\usepackage{microtype}
\usepackage{amsmath,amssymb,amsthm,mathtools}
\usepackage{enumitem}
\usepackage{needspace}
\usepackage[hypertexnames=false,colorlinks=true,linkcolor=blue,citecolor=blue,urlcolor=blue]{hyperref}
\usepackage[nameinlink,capitalize,noabbrev]{cleveref}
\usetikzlibrary{calc}

\theoremstyle{plain}
\newtheorem*{theoremPTW}{Theorem (Petermichl--Treil--Wick)}
\newtheorem{theorem}{Theorem}[section]

\newtheorem{lemma}[theorem]{Lemma}
\newtheorem{corollary}[theorem]{Corollary}
\theoremstyle{definition}

\theoremstyle{remark}
\newtheorem{remark}[theorem]{Remark}  

\hypersetup{
  pdftitle={Sharp Constants in the Carleson Embedding Theorem for Hardy Spaces},
  pdfauthor={Hasi Wulan and Wenchao Xu},
  pdfsubject={Sharp comparisons among geometric, kernel-testing, and embedding constants},
  pdfkeywords={Hardy space, Carleson measure, reproducing kernel thesis, Poisson kernel, sharp constant}
}

\title[Sharp Constants in the Carleson Embedding Theorem and the optimal bound \(e\) in Uchiyama's Lemma]
{Sharp Constants in the Carleson Embedding Theorem and the optimal bound \(e\) in Uchiyama's Lemma}

\author{Hasi Wulan and Wenchao Xu}

\address{Hasi Wulan\\ Department of Mathematics, Shantou University \\Shantou 515063, People's Republic of China.}
\email{wulan@stu.edu.cn }
\address{Wenchao Xu\\ Department of Mathematics, Shantou University \\Shantou 515063, People's Republic of China }
\email{17wcxu@stu.edu.cn}


\begin{document}
\pagestyle{plain}

\begin{abstract}
We determine sharp constants in the classical Carleson embedding theorem for \(H^{2}\). Let \(\mu\) be a
Carleson measure on the unit disc and let  \(J:H^2\to L^2(\mu)\) be the embedding.
We prove that
\[
\|J\|_{H^2\to L^2(\mu)}^2 \le e\sup_{\lambda\in\operatorname{supp}\mu} \|k_\lambda\|_{L^2(\mu)}^2,
\]
where \(k_\lambda\) is the normalized reproducing kernel of \(H^2\), and show that the constant \(e\) is optimal. This improves the estimate of Petermichl, Treil, and Wick~\cite{PTW07} and disproves their conjecture that \(2e\) is optimal. 
We also establish the sharp estimate
\[
\|J\|_{H^2\to L^2(\mu)}^2 \le 2\pi e\sup_{I\subset\mathbb T}\frac{\mu(S(I))}{|I|}.
\]
Here \(S(I)\) is the Carleson square associated with \(I\), and \(|I|\) denotes its unnormalized arc length. 

As applications of the two sharp estimates established above, we obtain the following results. First, we prove that the constant \(e\) in Uchiyama's lemma is optimal, confirming a conjecture of Petermichl, Treil, and Wick \cite{PTW07}. Second, we provide the exact norm \(e^{1/p}\) of the radial maximal operator from \(H^p\) to \(L^p(\mathbb T)\) for every \(0<p<\infty\), where \(\mathbb{T}\) denotes the unit circle. Third, we also improve the coefficient in a logarithmic bound for the \(H^\infty\) interpolation constant.
\end{abstract}

	

\footnotetext[1]
{This research is supported by the National Natural Science Foundation of China (Grant Number 12371131)}
	
\maketitle
\section{Introduction}\label{sec:introduction}
\vskip 8mm

Let \(\mathbb{D}\) denote the open unit disc of the complex plane and let \(\mathbb{T}\) denote the unit circle.
For \(0<p<\infty\), the Hardy space \(H^{p}\) consists of all analytic functions \(f\) on \(\mathbb{D}\) for which
\[
\|f\|^{p}_{H^{p}}:=\sup_{0\leq r<1}\frac{1}{2\pi}\int_0^{2\pi}|f(re^{i\theta})|^p\,d\theta<\infty.
\]
Throughout, \(m\) denotes normalized arc measure on \(\mathbb T\) with \(dm(e^{i\theta})=d\theta/(2\pi)\), and \(dA(z)=dx\,dy\) denotes the unnormalized area measure on \(\mathbb D\). For \(0<p<\infty\), let \(L^p(\mathbb T)\) denote the Lebesgue space on \(\mathbb T\) with respect to \(m\).
It is well known that the radial limit \(f(e^{i\theta})=\lim_{r\to 1^-} f(re^{i\theta})\) exists for almost every \(\theta\in[0,2\pi]\) if \(f\in H^p\). Moreover, the limit function \(f\) is in \(L^{p}(\mathbb{T})\) 
and
\begin{equation*}
\frac{1}{2\pi}\int_0^{2\pi}|f(e^{i\theta})|^p\,d\theta=\|f\|^{p}_{H^{p}}.
\end{equation*}

For \(\lambda\in\mathbb D\), the reproducing kernel of \(H^2\) is \(K_\lambda(z)=1/(1-\overline{\lambda}z)\), which satisfies \(f(\lambda)=\langle f,K_\lambda\rangle_{H^2}\) for all \(f\in H^2\). The corresponding normalized kernel is
\[
k_\lambda(z)=\frac{(1-|\lambda|^2)^{1/2}}{1-\overline\lambda z}.
\]

For an arc \(I\subset\mathbb T\), let \(|I|\) denote its unnormalized arc length. The  Carleson square \(S(I)\) associated with \(I\) is the set
\begin{equation}\label{eq:1}
S(I)=\left\{re^{i\theta}\in\mathbb{D}:e^{i\theta}\in I, \max\{0,1-|I|\}\le r<1\right\}.
\end{equation}
A finite positive Borel measure \(\mu\) on \(\mathbb D\) is  a Carleson measure if
\begin{equation}\label{eq:2}
\|\mu\|_{\mathrm{Car}}:=\sup_{I\subset\mathbb T}\frac{\mu(S(I))}{|I|}<\infty.
\end{equation}
The Carleson embedding theorem states that the embedding
\(J\colon H^2\to L^2(\mu)\), defined by \(Jf=f\), is bounded
if and only if \(\mu\) is a Carleson measure; see \cite{Carleson62,Duren70}. 
It is also well known (see~\cite{Garnett2007}) that \(\mu\) is a Carleson measure if and only if
\begin{equation}\label{eq:3}
\|\mu\|_{\mathrm{Ker}}:=\sup_{\lambda\in\mathbb D}\int_{\mathbb D}|k_\lambda(z)|^2\,d\mu(z)<\infty.
\end{equation}

The ``reproducing kernel thesis'' is the idea that it is sufficient to check the boundedness of an operator only on  reproducing kernels.  The classical Carleson embedding theorem provides such an example. 
The corresponding quantitative question is to determine the smallest
constant \(C\) such that
\[
\int_{\mathbb D}|f(z)|^2\,d\mu(z) \le C\|\mu\|_{\mathrm{Ker}}\|f\|_{H^2}^2
\]
for every Carleson measure \(\mu\) on \(\mathbb D\) and every \(f\in H^2\).
Nikolskii obtained the constant \(32\) and later improved it to \(16\) (see \cite[p.~151]{Nikolskii1986} and \cite[p.~105]{Nikolskii2002}, respectively). 
Using Carleson potentials and Green's formula, Petermichl, Treil, and Wick proved the following stronger estimate with constant \(2e\) \cite[Theorem~0.2]{PTW07}. They conjectured that \(2e\) is optimal~\cite[Section~1.2]{PTW07}.

\begin{theoremPTW}
Let \(\mu\) be a finite positive Borel measure on \(\mathbb D\), and suppose that
\[
A(\mu):=\sup_{\lambda\in \operatorname{supp}\mu }\int_{\mathbb D}|k_\lambda(z)|^2\,d\mu(z)<\infty.
\]
Then
\[
\int_{\mathbb D}|f(z)|^2\,d\mu(z) \le 2eA(\mu)\|f\|_{H^2}^2
\]
holds for all \(f\in H^{2}\).
\end{theoremPTW}

Note that in the Petermichl--Treil--Wick estimate, it suffices to test the embedding only on the kernels \(k_\lambda\) with \(\lambda\in\operatorname{supp}\mu\);
see also~\cite[p.~151]{Nikolskii1986}. 
Under the same testing condition, we show that the optimal constant is \(e\), thereby disproving the conjecture of Petermichl, Treil, and Wick.
\begin{theorem}\label{thm:1.1}
Let \(\mu\) be a finite positive Borel measure on \(\mathbb D\) with \(A(\mu)<\infty\). Then
\[
\int_{\mathbb D}|f(z)|^2\,d\mu(z) \le e\,A(\mu)\|f\|_{H^2}^2
\]
holds for all \(f\in H^{2}\) and the constant \(e\) is optimal.
\end{theorem}

The equivalence of the geometric Carleson  condition
\eqref{eq:2} and the reproducing kernel condition
\eqref{eq:3} is classical; see \cite{Garnett2007}. It is natural to ask how the corresponding
quantities \(\|\mu\|_{\mathrm{Car}}\) and \(\|\mu\|_{\mathrm{Ker}}\)
compare. The following theorem determines the best constants
in both directions. To the best of our knowledge, the optimal universal constants have not previously been determined.

\begin{theorem}\label{thm:1.2}
Let \(\mu\) be a Carleson measure on \(\mathbb D\). Then
\[
\frac{\|\mu\|_{\mathrm{Ker}}}{2\pi+2\arctan(2/\pi)} \le \|\mu\|_{\mathrm{Car}} \le \left(1+\frac{\sqrt{5}}{2}\right)\|\mu\|_{\mathrm{Ker}}.
\]
Both constants  are optimal.
\end{theorem}

The Carleson embedding theorem is one of the fundamental results in the theory of Hardy spaces. It asserts that there exists a universal constant \(C\) such that
\[
\int_{\mathbb D}|f(z)|^2\,d\mu(z) \leq C\|\mu\|_{\mathrm{Car}}\|f\|_{H^2}^2
\]
for all \(f\in H^2\) and Carleson measure \(\mu\) on \(\mathbb D\); see \cite{Carleson62,Duren1969,Hormander1967,Power1985} for different proofs. Despite the extensive literature on the Carleson embedding theorem, the sharp constant in the preceding inequality has remained unknown. Theorem~\ref{thm:1.3} below determines its exact value. This value does not follow directly from Theorems~\ref{thm:1.1} and~\ref{thm:1.2}, even though each of the two comparisons is individually sharp.
 
\begin{theorem}\label{thm:1.3}
Let \(\mu\) be a Carleson measure on \(\mathbb D\). Then
\[
\int_{\mathbb D}|f(z)|^2\,d\mu(z) \leq 2\pi e\|\mu\|_{\mathrm{Car}}\|f\|_{H^2}^2
\]
holds for all \(f\in H^{2}\) and the constant \(2\pi e\) is optimal.
\end{theorem}

For an analytic function \(f\) on  \(\mathbb D\), define its radial maximal function by 
\[
M_{\mathrm{rad}}f(e^{i\theta})=\sup_{0\le r<1}|f(re^{i\theta})|.
\]
Hardy and Littlewood \cite{HardyLittlewood1930}  established the boundedness of the radial maximal operator on Hardy
spaces  in 1930.
For \(p = 2\), an estimate of Burgess Davis~(see~\cite[Theorem~2.2]{Cowen1983}) gives \(\|M_{\mathrm{rad}}f\|_{L^2(\mathbb T)} \leq 2\|f\|_{H^2}\).
As an application of Theorem~\ref{thm:1.3}, we obtain the following sharp bound for every \(0<p<\infty\).
In particular, the bound for \(p = 2\) improves from \(2\) to \(\sqrt{e}\). 
\begin{theorem}\label{thm:1.4}
For every \(0<p<\infty\),
\[
\sup_{0\neq f\in H^p(\mathbb D)}\frac{\|M_{\mathrm{rad}}f\|_{L^p(\mathbb T)}}{\|f\|_{H^p(\mathbb D)}}=e^{1/p}.
\]
\end{theorem}

Another application concerns Uchiyama's lemma, a classical tool in complex analysis that arose in connection with the corona problem (see Nikolskii \cite[Appendix~3]{Nikolskii1986}). This lemma has applications to Carleson embeddings \cite{PTW07}, the John--Nirenberg inequality \cite{Knese2013}, and the reproducing kernel thesis for Hankel operators \cite{Treil2015}. For a bounded function \(\varphi\) on \(\mathbb D\), we write
\(
\|\varphi\|_\infty:=\sup_{z\in\mathbb D}|\varphi(z)|.
\)
Uchiyama's lemma (see~\cite[Corollary~1.2]{PTW07}) asserts that
\[
\frac{1}{2\pi}\int_{\mathbb D}|f(z)|^2\Delta\varphi(z)\log\frac{1}{|z|}\,dA(z) \leq e\|\varphi\|_\infty\|f\|_{H^2}^2
\]
for every bounded non-positive subharmonic function \(\varphi\in C^2(\mathbb D)\) and every \(f\in H^2\). A proof based on Green's formula is given by Petermichl, Treil, and Wick \cite{PTW07}. They also conjectured that the constant \(e\) is optimal~\cite[Section~1.2]{PTW07}. More recently, Fladung and Petermichl \cite[Theorem~2]{FladungPetermichl2025} established its optimality in a dyadic model of analytic Hardy spaces by means of the Bellman function method.

We confirm this conjecture in the classical unit disc setting. In fact, we establish a more general formulation of Uchiyama's lemma in terms of Riesz measures, without any smoothness assumption on the subharmonic function.
In contrast to the approach in \cite{PTW07}, where Uchiyama's lemma is used to prove the reproducing kernel thesis, we proceed in the reverse direction, deriving the upper bound from Theorem~\ref{thm:1.1} and establishing sharpness via Theorem~\ref{thm:1.4}.
\begin{theorem}\label{thm:1.5}
Let \(\varphi\) be a bounded non-positive subharmonic function on \(\mathbb D\), and let \(\mu_\varphi\) be its Riesz measure. Then
\[
\frac{1}{2\pi}\int_{\mathbb D} |f(z)|^2\log\frac{1}{|z|}\,d\mu_\varphi(z) \leq e\|\varphi\|_\infty\|f\|_{H^2}^2
\]
holds for all \(f\in H^{2}\) and the constant \(e\) is optimal.
\end{theorem}

The paper is organized as follows.
Section~\ref{sec:norm-comparison} proves
Theorem~\ref{thm:1.2}, which gives sharp comparisons
between the Carleson norm and the kernel testing norm.
Section~\ref{sec:general-measures} is devoted to the proof of
Theorem~\ref{thm:1.1}, the sharp reproducing kernel thesis.
Section~\ref{sec:geometric-embedding} proves the sharp estimate
for the embedding norm in terms of the Carleson norm in
Theorem~\ref{thm:1.3} and applies it to the radial
maximal operator to obtain Theorem~\ref{thm:1.4}.
Section~\ref{sec:uchiyama} is devoted to the proof of Theorem~\ref{thm:1.5}.
Finally, Section~\ref{sec:interpolation} applies
Theorem~\ref{thm:1.1} to obtain an improved bound
for the \(H^\infty\) interpolation constant.

\vskip 8mm
\section{The proof of Theorem~\ref{thm:1.2}}\label{sec:norm-comparison}
\vskip 8mm

We prove the two inequalities in Theorem~\ref{thm:1.2} separately. The right-hand inequality is established in Theorem~\ref{thm:2.2}, and the left-hand inequality is given in Theorem~\ref{thm:2.4}.

\subsection{The geometric Carleson norm via the kernel testing norm}
We first recall some basic facts about the pseudohyperbolic distance.
For \(w\in\mathbb D\), let \(\varphi_{w}(z)=(w-z)/(1-\overline{w}z)\)
be the involutive automorphism of \(\mathbb D\) interchanging \(0\) and \(w\).
The pseudohyperbolic distance is defined by
\[
\rho(z,w)=|\varphi_{z}(w)|,\quad z,w\in\mathbb{D}.
\]
It is invariant under automorphisms of \(\mathbb D\) and satisfies
\begin{equation}\label{eq:4}
1-\rho(z,w)^2=\frac{(1-|z|^2)(1-|w|^2)}{|1-\overline wz|^2}.
\end{equation}

\begin{lemma}\label{lem:2.1}
Let \(z_1,z_2\in\mathbb D\), and set \(d=\rho(z_1,z_2)\). If \(0<d\le 1/\sqrt{3}\), then
\begin{equation}\label{eq:5}
\inf_{w\in\mathbb D}\bigl\{\rho(w,z_1)^2+\rho(w,z_2)^2\bigr\}\geq2\left(\frac{1-\sqrt{1-d^2}}{d}\right)^2.
\end{equation}
\end{lemma}
\begin{proof}
Fix \(w\in\mathbb D\), and set \(s=|\varphi_w(z_1)|\). By invariance under automorphisms, \(\rho(\varphi_w(z_1),\varphi_w(z_2))=d\). The reverse triangle inequality for the pseudohyperbolic distance then gives
\[
\begin{aligned}
|\varphi_w(z_2)|
&=\rho(0,\varphi_w(z_2))\\
&\ge\frac{\bigl|\rho(0,\varphi_w(z_1))-\rho(\varphi_w(z_2),\varphi_w(z_1))\bigr|}{1-\rho(0,\varphi_w(z_1))\,\rho(\varphi_w(z_2),\varphi_w(z_1))}\\
&=\frac{|s-d|}{1-sd}.
\end{aligned}
\]
Hence
\[
|\varphi_w(z_1)|^2+|\varphi_w(z_2)|^2\ge s^2+\left(\frac{s-d}{1-sd}\right)^2:=g(s).
\]
Since \(0<d\le 1/\sqrt3\), we have
\[
g'(s)=2s+\frac{2(s-d)(1-d^2)}{(1-sd)^3}, \quad g''(s)=2+\frac{2(1-d^2)(1+2ds-3d^2)}{(1-sd)^4}>0.
\]
Thus \(g\) is strictly convex on \([0,1)\).  A direct calculation shows that \(g'(t)=0\) for 
\[
t=\frac{1-\sqrt{1-d^2}}{d}\in(0,1).
\]
Hence \(g\)  attains its unique minimum  at \(s=t\), and
\[
\min_{0\le s<1}g(s)=g(t)=2t^2.
\]
Since \(w\in\mathbb D\) was arbitrary, it follows that
\[
\inf_{w\in\mathbb D}\bigl\{\rho(w,z_1)^2+\rho(w,z_2)^2\bigr\}\ge 2t^2=2\left(\frac{1-\sqrt{1-d^2}}{d}\right)^2.
\]
\end{proof}

\begin{theorem}\label{thm:2.2}
Let \(\mu\) be a Carleson measure on \(\mathbb D\). Then
\begin{equation}\label{eq:6}
\|\mu\|_{\mathrm{Car}}\leq\left(1+\frac{\sqrt{5}}{2}\right)\|\mu\|_{\mathrm{Ker}}.
\end{equation}
Moreover, the constant \(1+\sqrt{5}/2\) is optimal.
\end{theorem}
\begin{proof}
Fix \(a=\sqrt5/2\), and let \(I\) be an arc of length \(h\), centered at \(e^{i\theta}\). First suppose that \(0<h<1/a\), and put \(\lambda=(1-a h)e^{i\theta}\). For \(z\in S(I)\),
\[
|1-\overline{\lambda}z| =(1-a h) \left|\frac{e^{i\theta}}{1-a h}-z\right|.
\]
A simple geometric argument shows that the points of \(S(I)\) farthest from \(e^{i\theta}/(1-a h)\) are the two inner corners \((1-h)e^{i(\theta\pm h/2)}\).
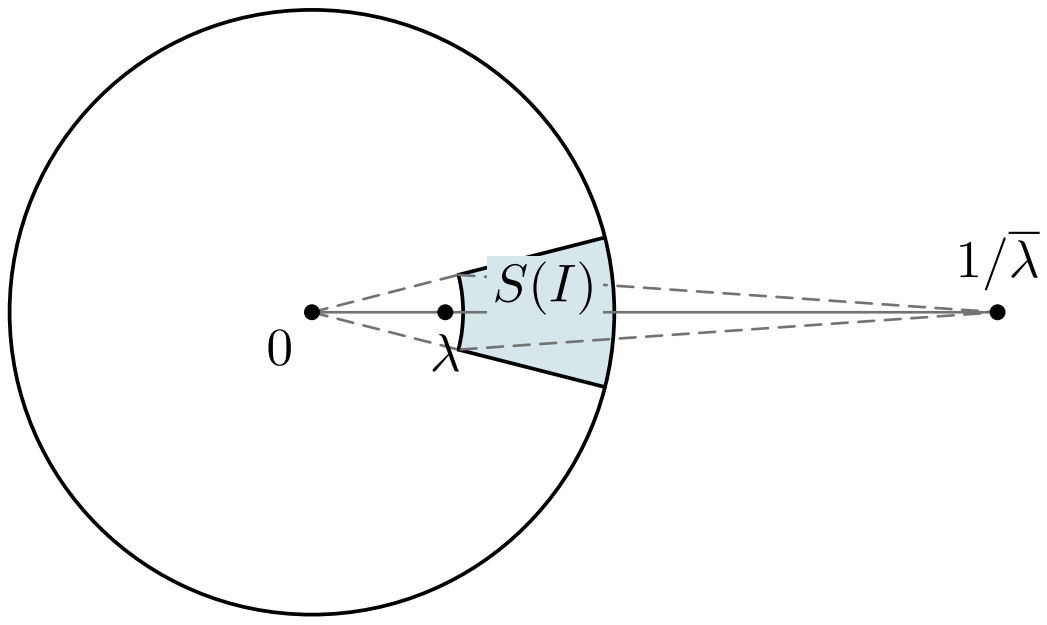
\begin{figure}[htbp]
\centering
\definecolor{figureaccent}{RGB}{22,122,145}
\begin{tikzpicture}[scale=2, >=stealth, line cap=round, line join=round,
    line width=0.6pt, every node/.style={font=\small, inner sep=2pt}]
    \def\ang{14.323945}
    \pgfmathsetmacro{\lam}{1-sqrt(5)/4}
    \pgfmathsetmacro{\ext}{1/\lam}
    \fill[fill=figureaccent!18] (-\ang:0.5) -- (-\ang:1)
        arc (-\ang:\ang:1) -- (\ang:0.5)
        arc (\ang:-\ang:0.5) -- cycle;
    \draw[draw=black,line width=0.7pt] (0,0) circle (1);
    \draw[draw=black,line width=0.7pt] (-\ang:0.5) -- (-\ang:1);
    \draw[draw=black,line width=0.7pt] (\ang:0.5) -- (\ang:1);
    \draw[draw=black,line width=0.7pt] (-\ang:0.5) arc (-\ang:\ang:0.5);
    \draw[draw=black!55,densely dashed,line width=0.5pt] (0,0) -- (-\ang:0.5);
    \draw[draw=black!55,densely dashed,line width=0.5pt] (0,0) -- (\ang:0.5);
    \draw[draw=black!55,line width=0.5pt] (0,0) -- (\ext,0);
    \draw[draw=black!55,densely dashed,line width=0.5pt] (\ang:0.5) -- (\ext,0) -- (-\ang:0.5);
    \node[circle,draw=none,fill=black,inner sep=0pt,minimum size=3pt,label=below left:{\(0\)}] at (0,0) {};
    \node[circle,draw=none,fill=black,inner sep=0pt,minimum size=3pt,label=below:{\(\lambda\)}] at (\lam,0) {};
    \node[circle,draw=none,fill=black,inner sep=0pt,minimum size=3pt,label=above:{\(1/\overline\lambda\)}] at (\ext,0) {};
    \node[fill=figureaccent!18,inner sep=1pt] at (0.77,0.08) {\(S(I)\)};
\end{tikzpicture}
\caption{The Carleson square and the testing point \(\lambda\).}
\label{fig:sector}
\end{figure}

 Thus, using \(1-\cos(h/2)\leq h^2/8\), we obtain
\begin{align*}
|1-\overline{\lambda}z|^2
&\leq\left|1-(1-a h)(1-h)e^{ih/2}\right|^2\\
&=[1-(1-a h)(1-h)]^2+2(1-a h)(1-h)\left(1-\cos\frac{h}{2}\right)\\
&\leq h^2\left[(1+a-a h)^2+\frac14\right].
\end{align*}
Since \(1-|\lambda|^2=a h(2-a h)\), it follows that
\begin{equation}\label{eq:7}
\frac{\mu(S(I))}{h}\leq\frac{(1+a-a h)^2+1/4}{a(2-a h)}\,\|\mu\|_{\mathrm{Ker}}.
\end{equation}
Setting \(t=2-a h\in(1,2)\), the coefficient in \eqref{eq:7} becomes
\[
G(t):=\frac{(t+a-1)^2+1/4}{a t}=\frac1a\left(t+\frac{(a-1)^2+1/4}{t}+2(a-1)\right).
\]
Since \((a-1)^2+1/4<1\), we have \(G^{\prime}(t)>0\) on \((1,2)\). Using \(a^2=5/4\), we obtain
\[
G(t)\leq G(2)=\frac{a^{2}+2a+5/4}{2a}=1+a.
\]
If \(h\geq1/a\), then
\[
\frac{\mu(S(I))}{h}\leq \frac{\mu(\mathbb D)}{h}\leq a\|\mu\|_{\mathrm{Ker}}\leq(1+a)\|\mu\|_{\mathrm{Ker}}.
\]
Taking the supremum over \(I\) proves \eqref{eq:6}.

To prove sharpness, let \(0<h<1\). Define \(z_h^\pm=(1-h)e^{\pm ih/2}\) and \(\mu_h=\delta_{z_h^+}+\delta_{z_h^-}.\) Consider the arc \(I_h = \{e^{i\theta} : |\theta| \leq h/2\}\). Then \(|I_h|=h\) and
\[
\mu_h(S(I_h)) = \delta_{z_h^+}(S(I_h)) + \delta_{z_h^-}(S(I_h)) = 1 + 1 = 2.
\]
It is easy to see that \(\mu_h(S(I))/|I|\leq 2/h\). Thus
\[
\|\mu_h\|_{\text{Car}} = \sup_{I \subset \mathbb{T}} \frac{\mu_h(S(I))}{|I|}=\frac{2}{h}.
\]
Let \(d_h=\rho(z_h^+,z_h^-)\). A direct calculation shows that, as \(h\rightarrow0^{+}\),
\[
d_h^2=\frac{|z_h^+-z_h^-|^2}{|1-\overline{z_h^-}z_h^+|^2}=\frac{4(1-h)^2\sin^2(h/2)}{h^2(2-h)^2+4(1-h)^2\sin^2(h/2)}\longrightarrow\frac15.
\]
Thus, \(d_h<1/\sqrt3\) for all sufficiently small \(h\). Since  \(1-|z_h^\pm|^2=h(2-h),\) the  standard identity
 \eqref{eq:4}  and  Lemma~\ref{lem:2.1}  give
\[
\begin{aligned}
\|\mu_h\|_{\mathrm{Ker}}
&=\sup_{w\in\mathbb D} \left( \frac{1-|\varphi_w(z_h^+)|^2}{1-|z_h^+|^2} + \frac{1-|\varphi_w(z_h^-)|^2}{1-|z_h^-|^2} \right)\\
&\leq\frac{2}{h(2-h)}\left[1-\left(\frac{1-\sqrt{1-d_h^2}}{d_h}\right)^2\right].
\end{aligned}
\]
Consequently,
\[
\liminf_{h\to0^+}\frac{\|\mu_h\|_{\mathrm{Car}}}{\|\mu_h\|_{\mathrm{Ker}}}\ge\lim_{h\to0^+}\frac{2-h}{1-\left(\dfrac{1-\sqrt{1-d_h^2}}{d_h}\right)^2}=1+\frac{\sqrt5}{2}.
\]
\end{proof}

\subsection{The kernel testing norm via the Carleson norm}\label{subsec:kernel-by-car}
We first recall the notation for pushforward measures, which will
be used in the sharpness argument and in subsequent sections.

Let \(\nu\) be a positive Borel measure on a Borel set \(\Omega\subset\mathbb C\) and  \(\varphi:\Omega\to\mathbb D\) a  measurable function. Define the measure \(\varphi_*\nu\) on \(\mathbb{D}\) as the pushforward
of \(\nu\) via \(\varphi\); that is
\[
(\varphi_*\nu)(E):=\nu(\varphi^{-1}(E))
\]
for every Borel set \(E\subset\mathbb D\).
By the  change of variables formula \cite[Section~3.6]{Bogachev2007}, we have
\[
\int_{\mathbb D}f\,d(\varphi_*\nu)=\int_\Omega f\circ\varphi\,d\nu
\]
for every nonnegative  measurable function \(f\) on \(\mathbb D\).

To prove the upper bound, we also need the following estimate for reproducing kernels outside Carleson squares.
For \(\lambda=re^{i\theta}\in\mathbb D\) and \(0<h<2\pi\), let \(S_\lambda(h)\) denote the Carleson square based on the closed arc of angular length \(h\) centered at \(e^{i\theta}\), with \(\theta=0\) when \(\lambda=0\). Set \(S_\lambda(2\pi)=\mathbb D\).

\begin{lemma}\label{lem:2.3}
Let \(\lambda \in \mathbb{D}\). Then
\[
\int_{0}^{2\pi} \sup_{z \in \mathbb{D} \setminus S_{\lambda}(h)} |k_{\lambda}(z)|^2 \, dh \le 2\pi + 2 \arctan \frac{2}{\pi}.
\]
\end{lemma}
\begin{proof}
The case \(\lambda=0\) is immediate. Write \(\lambda=re^{i\theta}\ne0\). For \(0<h<2\pi\), we have \(S_\lambda(h)=e^{i\theta}S_r(h)\). Thus, the substitution \(z=e^{i\theta}w\) gives
\[
\begin{aligned}
F_\lambda(h):=\sup_{z\in\mathbb D\setminus S_\lambda(h)}|k_\lambda(z)|^2=\sup_{w\in\mathbb D\setminus S_r(h)}|k_r(w)|^2=F_r(h).
\end{aligned}
\]
It therefore suffices to consider \(\lambda=r\in(0,1)\).
Write \(\mathbb D\setminus S_r(h)=A_h\cup R_h\), where
\[
\begin{aligned}
A_h&=\{z=\rho e^{i\theta}:0<\rho<1,\ h/2<|\theta|\le\pi\},\\
R_h&=\{z=\rho e^{i\theta}:0\le\rho<1-h,\ |\theta|\le h/2\}.
\end{aligned}
\]

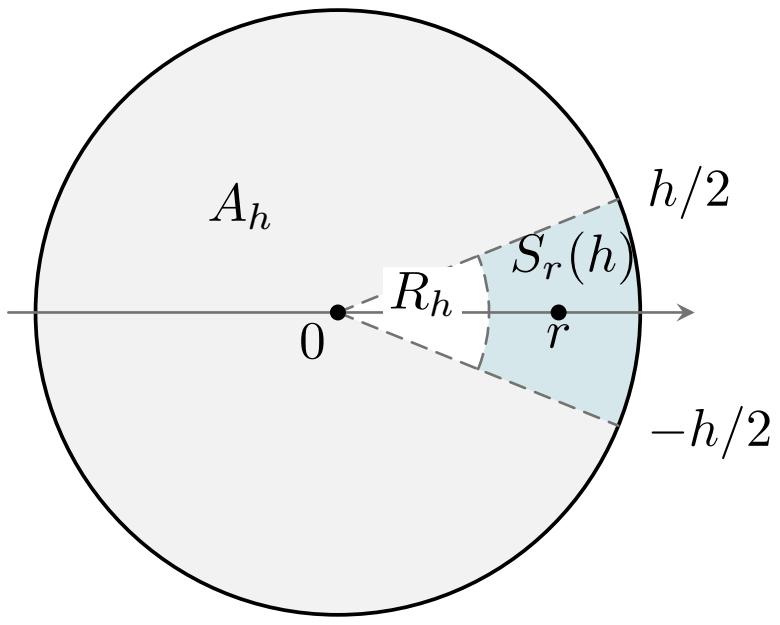
\begin{figure}[htbp]
\centering  
\definecolor{figureaccent}{RGB}{22,122,145}
\begin{tikzpicture}[scale=2, >=stealth, line cap=round, line join=round,
    line width=0.6pt, every node/.style={font=\small, inner sep=2pt}]
    \def\ang{22}
    \def\innerRad{0.5}
    \def\pointRad{0.73}

    \fill[black!5]
        (0,0) -- (\ang:1)
        arc (\ang:{360-\ang}:1)
        -- cycle;

    \fill[figureaccent!18]
        (-\ang:\innerRad) -- (-\ang:1)
        arc (-\ang:\ang:1)
        -- (\ang:\innerRad)
        arc (\ang:-\ang:\innerRad)
        -- cycle;

    \draw[draw=black,line width=0.7pt] (0,0) circle (1);
    \draw[draw=black!55,densely dashed,line width=0.5pt] (0,0) -- (\ang:1);
    \draw[draw=black!55,densely dashed,line width=0.5pt] (0,0) -- (-\ang:1);
    \draw[draw=black!55,densely dashed,line width=0.5pt]
        (-\ang:\innerRad)
        arc (-\ang:\ang:\innerRad);

    \draw[draw=black!55,line width=0.5pt,->] (-1.09,0) -- (1.18,0);

    \node[circle,draw=none,fill=black,inner sep=0pt,minimum size=3pt] at (0,0) {};
    \node[circle,draw=none,fill=black,inner sep=0pt,minimum size=3pt] at (\pointRad,0) {};

    \node[below left] at (0,0) {\(0\)};
    \node[below] at (\pointRad,0) {\(r\)};

    \node at (-0.32,0.35) {\(A_h\)};
    \node[fill=white,inner sep=1pt] at (0.28,0.06) {\(R_h\)};
    \node at (0.78,0.18) {\(S_r(h)\)};

    \node[right] at (\ang:1.06) {\(h/2\)};
    \node[right] at (-\ang:1.06) {\(-h/2\)};
\end{tikzpicture}
\caption{The decomposition
\(\mathbb D\setminus S_r(h)=A_h\cup R_h\).}
\label{fig:carleson-decomposition}
\end{figure}
We first show that the supremum of \(|k_r|^2\) over \(\mathbb D\setminus S_r(h)\) is determined by \(A_h\). Indeed, for \(0<h<1\), 
\[
\inf_{A_h}|1-rz|\le |1-re^{ih/2}|\le 1-r+\frac{rh}{2}\le 1-r(1-h)=\inf_{R_h}|1-rz|,
\]
whereas \(R_h=\varnothing\) for \(1\leq h<2\pi\). It therefore suffices to minimize \(|1-rz|\) over \(A_h\). 
For each fixed \(\rho\), the function
\[
|1-r\rho e^{i\theta}|^2 =1-2r\rho\cos\theta+r^2\rho^2
\]
is even and nondecreasing on \([0,\pi]\). Hence the infimum over \(A_h\) is obtained by letting \(|\theta|\rightarrow h/2\) and minimizing over the radial variable \(\rho\). By continuity,
\begin{equation}\label{eq:8}
F_{r}(h):=\sup_{z\in\mathbb D\setminus S_r(h)}|k_r(z)|^2=\frac{1-r^2}{\displaystyle\min_{0\leq \rho\leq 1}|1-r\rho e^{ih/2}|^2}.
\end{equation}
For fixed \(h\), the identity
\[
|1-r\rho e^{ih/2}|^2 =(r\rho-\cos(h/2))^2+\sin^2(h/2)
\]
reduces the minimization to finding the point of \([0,r]\) closest to \(\cos(h/2)\). 
The minimum is therefore attained at \(\rho=1\), \(\rho=\cos(h/2)/r\), or \(\rho=0\), according as \(\cos(h/2)\ge r\), \(0\le\cos(h/2)\le r\), or \(\cos(h/2)\le0\). Hence
\[
\min_{0\leq \rho\leq 1}|1-r\rho e^{ih/2}|^2=
\begin{cases}
1-2r\cos(h/2)+r^2, & \cos(h/2)\ge r,\\[3pt]
\sin^2(h/2), & 0\le\cos(h/2)\le r,\\[3pt]
1, & \cos(h/2)\le0.
\end{cases}
\]
Putting \(\alpha=\arccos r\) and integrating over the corresponding intervals, we obtain
\[
\begin{aligned}
\int_0^{2\pi}F_r(h)\,dh
&=\int_0^{2\pi}\sup_{0<\rho<1}|k_r(\rho e^{ih/2})|^2\,dh\\
&=\int_0^{2\alpha}\frac{1-r^2}{1-2r\cos(h/2)+r^2}\,dh+\int_{2\alpha}^{\pi}\frac{1-r^2}{\sin^2(h/2)}\,dh+\pi(1-r^2)\\
&=2\pi-2\arccos r+2r\sqrt{1-r^2}+\pi(1-r^2)\\
&=:G(r).
\end{aligned}
\]
It remains to maximize \(G\) over \(0<r<1\). Since \(G'(r)=4\sqrt{1-r^2}-2\pi r\) and \(G''(r)<0\), \(G\) attains its unique maximum at \(r_*=2/\sqrt{4+\pi^2}\). Hence
\[
\int_0^{2\pi}F_{r}(h)\,dh=G(r)\le G(r_*)=2\pi+2\arctan\frac{2}{\pi}.
\]
\end{proof}

\begin{theorem}\label{thm:2.4}
Let \(\mu\) be a Carleson measure on \(\mathbb D\). Then
\begin{equation}\label{eq:9}
\|\mu\|_{\mathrm{Ker}}\le\left(2\pi+2\arctan\frac{2}{\pi}\right)\|\mu\|_{\mathrm{Car}}.
\end{equation}
Moreover, the constant \(2\pi+2\arctan(2/\pi)\) is optimal.
\end{theorem}

\begin{proof}
Fix  \(\lambda=re^{i\theta}\neq0\). For \(0<h<2\pi\), let
\[
F(h)=F_{\lambda}(h)=\sup_{z\in\mathbb D\setminus S_\lambda(h)}|k_\lambda(z)|^2.
\]
The substitution \(z=e^{i\theta}w\) gives \(F(h)=F_{|\lambda|}(h)\). Thus \eqref{eq:8} gives \(\lim_{h\to2\pi^-}F(h)=1-|\lambda|^2\). We therefore set \(F(2\pi)=1-|\lambda|^2\), so that \(F\) is  nonincreasing and piecewise continuously differentiable on \((0,2\pi]\).
 For \(z\in\mathbb D\), let
\[
h_z=\inf\{h\in(0,2\pi]:z\in S_\lambda(h)\}.
\]
For \(0<h<h_z\), we have \(z\notin S_\lambda(h)\), and hence
\[
|k_\lambda(z)|^2\le F(h).
\]
Letting \(h\rightarrow h_z\)  and using the continuity of \(F\), we obtain
\[
\begin{aligned}
|k_\lambda(z)|^2\le F(h_z)=F(2\pi)+\int_{h_z}^{2\pi}(-F'(h))\,dh.
\end{aligned}
\]
Since the squares \(S_\lambda(h)\) increase with \(h\), we  have
\(\chi_{S_\lambda(h)}(z)=\chi_{[h_z,2\pi)}(h)\) for almost every \(h\in(0,2\pi)\). Thus,
by Fubini's theorem, the geometric Carleson condition and Lemma~\ref{lem:2.3}, we obtain
\[  
\begin{aligned}
\int_{\mathbb D}|k_\lambda(z)|^2\,d\mu(z)
&\le F(2\pi)\mu(\mathbb D) +\int_{\mathbb D}\int_0^{2\pi} \chi_{S_\lambda(h)}(z)(-F'(h))\,dh\,d\mu(z)\\
&=F(2\pi)\mu(\mathbb D) +\int_0^{2\pi}\mu(S_\lambda(h))(-F'(h))\,dh\\
&\le\|\mu\|_{\mathrm{Car}} \left(2\pi F(2\pi)+\int_0^{2\pi}h(-F'(h))\,dh\right)\\
&=\|\mu\|_{\mathrm{Car}}\int_0^{2\pi}F(h)\,dh\\
&\le\left(2\pi+2\arctan\frac2\pi\right)\|\mu\|_{\mathrm{Car}}.
\end{aligned}
\]
For \(\lambda=0\), the estimate follows from \(\mu(\mathbb D)\le 2\pi\|\mu\|_{\mathrm{Car}}\).
Taking the supremum over \(\lambda\in\mathbb D\) proves \eqref{eq:9}.

To prove sharpness, fix \(r=r_*=2/\sqrt{4+\pi^2}\). The identity
\[
|1-r\rho e^{i\theta}|^2=(r\rho-\cos\theta)^2+\sin^2\theta
\]
shows that the maximum of \(|k_r(\rho e^{i\theta})|^2\) over \(0\le\rho\le1\) is attained at
\[
\rho_*(\theta)=
\begin{cases}
0, & \cos\theta\le0,\\[2pt]
\dfrac{\cos\theta}{r}, & 0<\cos\theta<r,\\[4pt]
1, & \cos\theta\ge r.
\end{cases}
\]
For \(0<\delta<1\), let
\[
\rho_\delta(\theta)=
\begin{cases}
\delta,&\cos\theta\le0,\\[3pt]
\dfrac{\cos\theta}{r},&0<\cos\theta<r,\\[5pt]
1-\delta,&\cos\theta\ge r.
\end{cases}
\]
Let \(\varphi_\delta(e^{i\theta})=\rho_\delta(\theta)e^{i\theta}\)  and define \(\mu_\delta=(\varphi_\delta)_*m\).
For every arc \(I\subset\mathbb T\), 
\[
\begin{aligned}
\mu_\delta(S(I))
&=\int_{\mathbb{T}}\chi_{S(I)}(\rho_\delta(\theta)e^{i\theta})\,dm(e^{i\theta})\\
&\le\int_{\mathbb{T}}\chi_I(e^{i\theta})\,dm(e^{i\theta})\\
&=\frac{|I|}{2\pi}.
\end{aligned}
\]
Equality holds for \(I=\mathbb T\), so \(\|\mu_\delta\|_{\mathrm{Car}}=1/(2\pi)\). 
Since \(\rho_\delta\to\rho_*\) uniformly and \(k_r\) is continuous on \(\overline{\mathbb D}\), the functions \(|k_r(\rho_\delta(\theta)e^{i\theta})|^2\) converge uniformly  to \(\sup_{0<\rho<1}|k_r(\rho e^{i\theta})|^2\). Hence, by the definition of \(\mu_\delta\) and the change of variables formula,
\[
\begin{aligned}
\liminf_{\delta\rightarrow0} \frac{\|\mu_\delta\|_{\mathrm{Ker}}}{\|\mu_\delta\|_{\mathrm{Car}}}\ge\lim_{\delta\rightarrow0}2\pi\int_{\mathbb D}|k_r|^2\,d\mu_\delta=\int_0^{2\pi}\sup_{0<\rho<1}|k_r(\rho e^{i\theta})|^2\,d\theta.
\end{aligned}
\]
By  symmetry and the substitution \(h=2\theta\), the last integral equals
\[
\int_0^{2\pi}F_{r}(h)\,dh=G(r)=2\pi+2\arctan\frac2\pi
\] 
as computed in the proof of Lemma~\ref{lem:2.3}. This proves sharpness.
\end{proof}

\vskip 8mm
\section{The proof of Theorem~\ref{thm:1.1}}\label{sec:general-measures}
\vskip 8mm

For the upper bound, we first treat finitely supported positive measures by reducing the estimate to a Gram matrix inequality, and then pass to general Carleson measures. Finally, we construct measures and outer functions to show that the constant \(e\) is optimal.

\subsection{The upper estimate for finitely supported measures}   
 A positive Borel measure \(\nu\) on \(\mathbb D\) is called finitely supported if its support is finite.   The nonzero finitely supported positive measures on \(\mathbb D\) are precisely those of the form
\(
\nu=\sum_{j=1}^{N}\lambda_j\delta_{z_j},\lambda_j>0,
\)
where \(z_1,\ldots,z_N\) are distinct points in \(\mathbb D\) and \(\delta_z\) denotes the unit point mass at \(z\).
The Gram matrix associated with \(\nu\) is 
\[
G=\left(\left\langle\sqrt{\lambda_i}K_{z_i},\sqrt{\lambda_j}K_{z_j}\right\rangle_{H^2}\right)_{i,j=1}^{N}.
\]
We first express the embedding norm  in terms of \(G\). By duality and the reproducing property,
\[
\begin{aligned}
\sup_{\|f\|_{H^2}=1}\int_{\mathbb D}|f|^2\,d\nu
&=\sup_{\|f\|_{H^2}=1}\sum_{j=1}^{N}\lambda_j|f(z_j)|^2\\
&=\sup_{\|f\|_{H^2}=1}\sup_{\|c\|_2=1}\left|\sum_{j=1}^{N}c_j\sqrt{\lambda_j}\,f(z_j)\right|^2\\
&=\sup_{\|c\|_2=1}\sup_{\|f\|_{H^2}=1}\left|\left\langle f,\sum_{j=1}^{N}\overline{c_j}\sqrt{\lambda_j}K_{z_j}\right\rangle_{H^2}\right|^2\\
&=\sup_{\|c\|_2=1}\left\|\sum_{j=1}^{N}\overline{c_j}\sqrt{\lambda_j}K_{z_j}\right\|_{H^2}^2\\
&=\sup_{\|c\|_2=1}c^*Gc=\|G\|.
\end{aligned}
\]
Here \(c=(c_1,\ldots,c_N)^{\mathsf T}\in\mathbb C^N\), \(\|\cdot\|_2\) denotes the Euclidean norm, and \(\|G\|\) is the corresponding operator norm. The last equality holds because \(G\) is positive semidefinite. Moreover, for each \(1\le i\le N\),
\[
\int_{\mathbb D}|k_{z_i}|^2\,d\nu =\sum_{j=1}^{N}\lambda_j|k_{z_i}(z_j)|^2 =\sum_{j=1}^{N}\lambda_j\frac{1-|z_i|^2}{|1-\overline{z_i}z_j|^2}.
\]
Thus, for finitely supported measures \(\nu\), the  upper estimate is equivalent to
\begin{equation}\label{eq:10}
\|G\| \le e\max_{1\le i\le N} \sum_{j=1}^{N}\lambda_j \frac{1-|z_i|^2}{|1-\overline{z_i}z_j|^2}.
\end{equation}

The following lemma is a consequence of the Dobrushin--Scott--Sokal zero-free criterion for repulsive gas partition functions; (see~\cite[Corollary~5.2]{ScottSokal2005}).
\begin{lemma}\label{lem:3.1}
Let \(\nu=\lambda_1\delta_{z_1}+\cdots+\lambda_N\delta_{z_N}\), where \(\lambda_1,\ldots,\lambda_N>0\) and \(z_1,\ldots,z_N\in\mathbb D\) are distinct, and let \(G\) be its associated Gram matrix. Suppose that there exist \(r_1,\ldots,r_N\in[0,1)\) such that
\[
\frac{\lambda_i}{e(1-|z_i|^2)} \le r_i\prod_{\substack{1\le j\le N\\j\ne i}} \frac{1-r_j}{1-\rho(z_i,z_j)^2r_j}, \qquad 1\le i\le N.
\]
Then \(\det(I_N-tG)\ne0\) whenever \(|t|\le e^{-1}\).
\end{lemma}
\begin{proof}
Let \(K=(\langle k_{z_i},k_{z_j}\rangle_{H^2})_{i,j=1}^{N}\) and \(D=\operatorname{diag}(\sqrt{\lambda_i/(1-|z_i|^2)})_{i=1}^{N}\).
The Cauchy determinant formula (see Peres and Vir\'ag~\cite{PV05}) gives
\[
\det K=\prod_{1\le i<j\le N}\rho(z_i,z_j)^2.
\]
Since \(G=DKD\), we have
\begin{equation}\label{eq:11}
\det G=(\det D)^2\det K=\left(\prod_{i=1}^{N}\frac{\lambda_i}{1-|z_i|^2}\right)\prod_{1\le i<j\le N}\rho(z_i,z_j)^2.
\end{equation}
For  \(S\subseteq\{1,\ldots,N\}\), let \(G[S]=(G_{ij})_{i,j\in S}\) denote the corresponding principal submatrix. By the principal-minor expansion and \eqref{eq:11}, we obtain
\[
\begin{aligned}
\det(I_N-tG)
&=\sum_{S\subseteq\{1,\ldots,N\}}(-t)^{|S|}\det G[S]\\
&=\sum_{S\subseteq\{1,\ldots,N\}}\left(\prod_{i\in S}\frac{-t\lambda_i}{1-|z_i|^2}\right)\prod_{\substack{i,j\in S\\i<j}}\rho(z_i,z_j)^2\\
&=:Z(t).
\end{aligned}
\]
Here  \(|S|\) denotes the cardinality of \(S\), and \(I_N\) is the \(N\times N\) identity matrix. 
For \(|t|\le e^{-1}\), the hypothesis gives
\[
\left|\frac{t\lambda_i}{1-|z_i|^2}\right| \le r_i\prod_{\substack{1\le j\le N\\j\ne i}} \frac{1-r_j}{1-\rho(z_i,z_j)^2r_j}, \qquad 1\le i\le N.
\]
Applying the Dobrushin–Scott–Sokal zero-free criterion for repulsive lattice gas partition functions to \(Z(t)\), we obtain \(\det(I_N-tG)\neq 0\) whenever \(|t|\leq e^{-1}\).
\end{proof}

\begin{lemma}\label{lem:3.2}
For a measure \(\nu\) of the form \(\lambda_1\delta_{z_1}+\cdots+\lambda_N\delta_{z_N}\), with \(\lambda_1,\ldots,\lambda_N>0\) and distinct points \(z_1,\ldots,z_N\in\mathbb D\), we have
\begin{equation}\label{eq:12}
\|J\|_{H^2\to L^2(\nu)}^2\le e\sup_{\lambda\in\operatorname{supp}\nu}\|k_\lambda\|_{L^2(\nu)}^2.
\end{equation}
\end{lemma}
\begin{proof}
Let \(G\) be the Gram matrix associated with \(\nu\), and let
\[
M=\max_{1\le i\le N}\sum_{j=1}^{N}\lambda_j\frac{1-|z_i|^2}{|1-\overline{z_i}z_j|^2}>0.
\]
By the preceding reduction, \eqref{eq:12} is equivalent to the inequality \eqref{eq:10}, namely \(\|G\|\le eM\).
By homogeneity, it suffices to prove \(\|G\|\le e\) under the normalization
\begin{equation}\label{eq:13}
\max_{1\le i\le N}\sum_{j=1}^{N}\lambda_j\frac{1-|z_i|^2}{|1-\overline{z_i}z_j|^2}=1.
\end{equation} By \eqref{eq:13} and the identity \eqref{eq:4},  we obtain
\begin{equation}\label{eq:14}
\frac{\lambda_i}{1-|z_i|^2}+\sum_{\substack{1\le j\le N\\j\ne i}}\frac{\lambda_j(1-\rho(z_i,z_j)^2)}{1-|z_j|^2}\le1,\qquad 1\le i\le N.
\end{equation}
To apply Lemma~\ref{lem:3.1}, take \(r_i=\lambda_i/(1-|z_i|^2+\lambda_i)\), \(1\leq i\leq N\). For each \(i\), using \(\log(1+x)\le x\), \eqref{eq:14}, and \(e^x\ge1+x\), we obtain
\[
\begin{aligned}
r_i\prod_{\substack{1\le j\le N\\j\ne i}}\frac{1-r_j}{1-\rho(z_i,z_j)^2r_j}
&=\frac{\lambda_i}{1-|z_i|^2+\lambda_i}\prod_{\substack{1\le j\le N\\j\ne i}}\left(1+\frac{\lambda_j(1-\rho(z_i,z_j)^2)}{1-|z_j|^2}\right)^{-1}\\
&\ge\frac{\lambda_i}{1-|z_i|^2+\lambda_i}\exp\left(-\sum_{\substack{1\le j\le N\\j\ne i}}\frac{\lambda_j(1-\rho(z_i,z_j)^2)}{1-|z_j|^2}\right)\\
&\ge\frac{\lambda_i\exp\!\left(\frac{\lambda_i}{1-|z_i|^2}-1\right)}{1-|z_i|^2+\lambda_i}\\
&\ge\frac{\lambda_i}{e(1-|z_i|^2)}.
\end{aligned}
\]
Thus, the hypotheses of Lemma~\ref{lem:3.1} are satisfied, and hence \(\det(I_N-tG)\ne0\) whenever \(|t|\le e^{-1}\).
Since \(G\) is positive semidefinite, its eigenvalues \(\gamma_1,\ldots,\gamma_N\) are nonnegative and
\[
\det(I_N-tG)=\prod_{j=1}^N(1-t\gamma_j).
\]
Hence \(\gamma_j<e\) for each \(j\), and therefore
\(
\|G\|=\max_{1\le j\le N}\gamma_j<e.
\)

\end{proof}

\subsection{Extension to general measures}

We now extend the finite-support estimate to general Carleson measures.

\begin{proof}[Proof of the upper bound in Theorem~\ref{thm:1.1}]
Let \(K\subset\mathbb D\) be compact. For each \(n\ge1\),  we can choose a finite Borel partition \(\{E_{n,j}\}_{j=1}^{N_n}\) of \(K\) with \(\operatorname{diam}(E_{n,j})<1/n\). 
For each \(j\) such that \(\mu(E_{n,j})>0\), choose \(z_{n,j}\in E_{n,j}\cap\operatorname{supp}\mu\), and define \[\nu_n=\sum_{\mu(E_{n,j})>0}\mu(E_{n,j})\,\delta_{z_{n,j}}.\]
For every \(g\in C(K)\), the definition of \(\nu_n\) gives
\begin{equation}\label{eq:15}
\begin{aligned}
\left|\int_K g\,d\nu_n-\int_K g\,d\mu\right|
&=\left|\sum_{\mu(E_{n,j})>0}\left(\mu(E_{n,j})g(z_{n,j})-\int_{E_{n,j}}g(z)\,d\mu(z)\right)\right|\\
&\le\sum_{\mu(E_{n,j})>0}\int_{E_{n,j}}|g(z_{n,j})-g(z)|\,d\mu(z)\\
&\le\mu(K)\sup_{\substack{z,w\in K\\|z-w|\le 1/n}}|g(z)-g(w)|\longrightarrow 0.
\end{aligned}
\end{equation}
Here we used \(z_{n,j}\in E_{n,j}\) and \(\operatorname{diam}(E_{n,j})<1/n\), while the convergence follows from the uniform continuity of \(g\) on \(K\).
By \eqref{eq:15} and the uniform continuity of \((\lambda,z)\mapsto |k_\lambda(z)|^2\) on \(K\times K\),
\[
\sup_{\lambda\in K}\left|\int_K|k_\lambda|^2\,d\nu_n-\int_K|k_\lambda|^2\,d\mu\right|\longrightarrow0.
\]
Combining this uniform convergence with \(\operatorname{supp}\nu_n\subset K\cap\operatorname{supp}\mu\), we obtain
\begin{equation}\label{eq:16}
\limsup_{n\to\infty} \sup_{\lambda\in\operatorname{supp}\nu_n}\int_K |k_\lambda|^2\,d\nu_n\le\sup_{\lambda\in\operatorname{supp}\mu}\int_{\mathbb D}|k_\lambda|^2\,d\mu.
\end{equation}
Fix \(f\in H^2\) with \(\|f\|_{H^2}=1\). Applying Lemma~\ref{lem:3.2}, and using \eqref{eq:15} and \eqref{eq:16}, we obtain
\[
\begin{aligned}
\int_K|f|^2\,d\mu
&=\lim_{n\to\infty}\int_K|f|^2\,d\nu_n\\
&\le e\limsup_{n\to\infty}\sup_{\lambda\in\operatorname{supp}\nu_n}\int_K|k_\lambda|^2\,d\nu_n\\
&\le e\sup_{\lambda\in\operatorname{supp}\mu}\int_{\mathbb D}|k_\lambda|^2\,d\mu.
\end{aligned}
\]
Taking \(K=\{z:|z|\le r\}\) and letting \(r\rightarrow1\), we apply monotone convergence and then take the supremum over all \(f\in H^2\) with \(\|f\|_{H^2}=1\) to obtain the  upper bound.
\end{proof}

\subsection{Sharpness of the constant \texorpdfstring{\(e\)}{e}} 
The following lemma constructs nested sets \((E_j)_{j\ge0}\), radii \((r_j)_{j\ge1}\), and a function \(f\) such that the averages of \(P_{r_j}*f\) over \(E_{j-1}\setminus E_j\) satisfy a lower bound. The construction is inspired by Os\k{e}kowski's proof of the sharpness of the dyadic geometric maximal inequality~\cite[Section~2.3]{Osekowski2017}.
For \(f\in L^1(\mathbb T)\),  the Poisson integral of \(f\) given by
\[
(P_r*f)(e^{i\theta})=\int_{\mathbb{T}}P_r(\theta-t)f(e^{it})dm(e^{it}),
\]
where \(P_r(s)\) is the Poisson kernel.

\begin{lemma}\label{lem:3.3}
For \(q,\eta\in (0,1)\), there exist sets \(E_0\supset E_1\supset\cdots\) on \(\mathbb T\) and radii \(r_j\in(1-\eta,1)\) for \(j\ge1\) such that \(m(E_j)=q^j\) for \(j\ge0\) and 
\[
f=(1-q)\sum_{k=0}^{\infty}\chi_{E_k}
\]
belongs to \(L^1(\mathbb T)\). Moreover, 
\begin{equation}\label{eq:17}
\frac{1}{m(E_{j-1}\setminus E_j)} \int_{E_{j-1}\setminus E_j}P_{r_j}*f\,dm \ge j(1-q)+q-\eta,\qquad j\ge1.
\end{equation}
\end{lemma}

\begin{proof} 
We construct the sets \(E_j\) and the radii \(r_j\) recursively, starting with \(E_0=\mathbb T\). Fix \(j\ge1\) and suppose that \(E_0,\ldots,E_{j-1}\) have been constructed with \(m(E_k)=q^k\) for \(0\le k<j\). At each preceding step \(1\le k<j\), the radius \(r_k\in(1-\eta,1)\) and the partition of \(E_{k-1}\) were chosen to satisfy \eqref{eq:18} and \eqref{eq:19}, respectively.
Define
\[
f_j=(1-q)\sum_{k=0}^{j-1}\chi_{E_k}+q\chi_{E_{j-1}}.
\]
Since \(P_r*f_j\to f_j\) in \(L^1(\mathbb T)\) as \(r\to1^-\),  we can choose \(r_j\in(1-\eta,1)\)  such that 
\begin{equation}\label{eq:18}
\|P_{r_j}*f_j-f_j\|_{L^{1}(\mathbb{T})}\le \frac{\eta}{2}(1-q)q^{j-1}.
\end{equation}
 By the uniform continuity of \(P_{r_j}\),  we may obtain a finite partition \(\mathcal P_{j-1}\) of \(E_{j-1}\) by subdividing its components into pairwise disjoint arcs such that, for every \(I\in\mathcal P_{j-1}\),
\begin{equation}\label{eq:19}
\sup_{\substack{e^{i\theta}\in\mathbb{T}\\ e^{it},\,e^{i\psi}\in I}}\bigl|P_{r_j}(\theta-t)-P_{r_j}(\theta-\psi)\bigr|<\frac{\eta}{4}.
\end{equation}
For each \(I\in\mathcal P_{j-1}\), let \(J_I\subset I\) be the concentric subarc with \(m(J_I)=qm(I)\),  and let \(E_{j}=\bigcup_{I\in\mathcal P_{j-1}}J_I.\)
Then \(E_j\subset E_{j-1}\) and
\[
m(E_j)=\sum_{I\in\mathcal P_{j-1}}m(J_I)=q\sum_{I\in\mathcal P_{j-1}}m(I)=q\,m(E_{j-1})=q^j.
\]
This completes the  construction. Moreover,
\[
\|f\|_{L^1(\mathbb T)} =(1-q)\sum_{k=0}^{\infty}m(E_k) =(1-q)\sum_{k=0}^{\infty}q^k=1.
\]
Similarly, \(\|f_j\|_{L^1(\mathbb T)}=1\).

It remains to verify \eqref{eq:17}. Fix \(j\ge1\) and \(I\in\mathcal P_{j-1}\). By construction, for \(k\ge j\), each \(L\in\mathcal P_{k-1}\) is either contained in \(I\) or disjoint from \(I\). 
Hence
\[
\begin{aligned}
m(E_k\cap I)=\sum_{L\in\mathcal P_{k-1}}m(J_L\cap I)=q\sum_{L\in\mathcal P_{k-1}}m(L\cap I)=q\,m(E_{k-1}\cap I).
\end{aligned}
\]
Iterating gives \(m(E_k\cap I)=q^{k-j+1}m(I)\) for \(k\ge j-1\). 
Using the definitions of \(f\) and \(f_j\), we obtain
\begin{equation}\label{eq:20} 
\begin{aligned}
\int_I(f-f_j)\,dm
&=\int_I((1-q)\sum_{k=j}^{\infty}\chi_{E_k}-q\chi_{E_{j-1}})\,dm\\
&=(1-q)\sum_{k=j}^{\infty}m(E_k\cap I)-q\,m( I)\\
&=0.
\end{aligned}
\end{equation}
Since \(f-f_j\) vanishes on \(\mathbb T\setminus E_{j-1}\), 
we may use \eqref{eq:20} to subtract \(P_{r_j}(\theta-\psi_I)\) from the kernel on each \(I\), where \(e^{i\psi_I}\in I\).
By \eqref{eq:19}, for \(e^{i\theta}\in\mathbb T\), 
\begin{equation}\label{eq:21}
\begin{aligned}
\left|P_{r_j}*(f-f_j)(e^{i\theta})\right|
&\le\sum_{I\in\mathcal P_{j-1}}\int_I\left|P_{r_j}(\theta-t)-P_{r_j}(\theta-\psi_I)\right||f-f_j|\,dm\\
&\le\frac{\eta}{4}\|f-f_{j}\|_{L^{1}(\mathbb{T})}\\
&\le\frac{\eta}{2}.
\end{aligned}
\end{equation}
Finally, let \(A_j=E_{j-1}\setminus E_j\). Since \(m(A_j)=(1-q)q^{j-1}\) and \(f_j=j(1-q)+q\) on \(A_j\),
estimates \eqref{eq:21} and  \eqref{eq:18} give
\[
\begin{aligned}
\int_{A_j}P_{r_j}*f\,dm
&\ge \int_{A_j}P_{r_j}*f_j\,dm-\frac{\eta}{2}m(A_j)\\
&=\int_{A_j}f_j\,dm+\int_{A_j}(P_{r_j}*f_j-f_j)\,dm-\frac{\eta}{2}m(A_j)\\
&\ge\left(j(1-q)+q-\eta\right)m(A_j),
\end{aligned}
\]
Dividing by \(m(A_j)\) gives \eqref{eq:17}.
\end{proof}

\begin{proof}[Proof of the sharpness of Theorem~\ref{thm:1.1}]
Fix \(0<q, \eta<1\). Let \((E_j)_{j\ge0}\), \((r_j)_{j\ge1}\), and \(f\) be given by Lemma~\ref{lem:3.3}.  Since the sets \(E_j\) are decreasing, the sets \(A_j=E_{j-1}\setminus E_j\) for \(j\geq1\) are pairwise disjoint. Moreover, \(E_0=\mathbb T\) and \(m(E_j)=q^j\to0\), so
\[
\bigcup_{j=1}^{\infty}A_j =\mathbb T\setminus\bigcap_{j=0}^{\infty}E_j, \qquad m\!\left(\bigcap_{j=0}^{\infty}E_j\right) =\lim_{j\to\infty}q^j=0.
\]
Thus \(\mathcal A=(A_j)_{j\ge1}\) is a partition of \(\mathbb T\) up to a set of measure zero.
Let \(\varphi_{r_{j}}(e^{i\theta})=r_{j}e^{i\theta}\) and define
\begin{equation}\label{eq:22}
\mu_{\mathcal A}=\sum_{j=1}^{\infty}(\varphi_{r_j})_{\ast}(m|_{A_j}),
\end{equation}
where \(m|_{A_j}\) is defined by \((m|_{A_j})(E)=m(E\cap A_j)\) for every Borel set \(E\subset\mathbb T\).

We first estimate the kernel testing quantity.
For \(\lambda=\rho e^{i\varphi}\in\mathbb D\),  the identity
\[
|1-\rho r_j e^{it}|^2-r_j|1-\rho e^{it}|^2 =(1-r_j)(1-\rho^2r_j)\ge0
\]
gives
\[
|k_\lambda(r_je^{i\theta})|^2 \le \frac1{r_j}P_\rho(\theta-\varphi).
\]
Since \(r_j>1-\eta\) and the sets \(A_j\)  partition  \(\mathbb T\) up to a null set, we have
\[
\begin{aligned}
\int_{\mathbb D}|k_\lambda(z)|^2\,d\mu_{\mathcal A}(z)
&=\sum_{j=1}^{\infty}\int_{A_j}|k_\lambda(r_je^{i\theta})|^2\,dm(e^{i\theta})\\
&\le \sum_{j=1}^{\infty}\frac{1}{r_j}\int_{A_j}P_\rho(\theta-\varphi)\,dm(e^{i\theta})\\
&\le \frac{1}{1-\eta}\int_{\mathbb T}P_\rho(\theta-\varphi)\,dm(e^{i\theta})\\
&=\frac{1}{1-\eta}.
\end{aligned}
\]Taking the supremum over \(\lambda\in\operatorname{supp}\mu_{\mathcal A}\), we obtain
\begin{equation}\label{eq:23}
\sup_{\lambda\in\operatorname{supp}\mu_{\mathcal A}} \|k_\lambda\|_{L^2(\mu_{\mathcal A})}^2 \le \frac{1}{1-\eta}.
\end{equation}

 We next construct a test function \(F\in H^2\). By definition,  \(f=j(1-q)\) on \(A_j\) and \(m(A_j)=(1-q)q^{j-1}\). Since \(qe^{1-q}<1\), we obtain
\[
\int_{\mathbb T}e^f\,dm =\sum_{j=1}^{\infty}m(A_j)e^{j(1-q)} =(1-q)e^{1-q}\sum_{j=0}^{\infty}(qe^{1-q})^j <\infty.
\]
Together with \(f\in L^1(\mathbb T)\), established in Lemma~\ref{lem:3.3}, this allows us to define the outer function
\[
F(z)=\exp\left(\frac12\int_{\mathbb{T}}\frac{e^{it}+z}{e^{it}-z}f(e^{it})\,dm(e^{it})\right).
\]
Then  \(F\in H^2\) and  \(|F|^2=e^f\) almost everywhere on \(\mathbb T\). Moreover,
\(|F(re^{i\theta})|^2=\exp\bigl((P_r*f)(e^{i\theta})\bigr)\) and \(\|F\|_{H^2}^2=\|e^f\|_{L^{1}(\mathbb{T})}.\)
The definition of \(\mu_{\mathcal A}\) in \eqref{eq:22}, Jensen's inequality, and
\eqref{eq:17} give
\begin{equation}\label{eq:24}
\begin{aligned}
\int_{\mathbb D}|F|^2\,d\mu_{\mathcal A}
&=\sum_{j=1}^{\infty}\int_{A_j} \exp(P_{r_j}*f)\,dm\\
&\ge\sum_{j=1}^{\infty}m(A_j) \exp\!\left(\frac1{m(A_j)} \int_{A_j}P_{r_j}*f\,dm\right)\\
&\ge  e^{q-\eta} \sum_{j=1}^{\infty}m(A_j)e^{j(1-q)}\\
&=e^{q-\eta}\|F\|_{H^2}^2.
\end{aligned}
\end{equation}
Combining  \eqref{eq:24} and \eqref{eq:23}, we obtain
\begin{equation}\label{eq:25}
\frac{\int_{\mathbb D}|F|^2\,d\mu_{\mathcal A}}{\|F\|_{H^2}^2\sup_{\lambda\in\operatorname{supp}\mu_{\mathcal A}}\|k_\lambda\|_{L^2(\mu_{\mathcal A})}^2}\ge(1-\eta)e^{q-\eta}.
\end{equation}
Letting \(\eta\to0^+\) and then \(q\to1^-\) proves that the constant \(e\) is optimal.

\end{proof}

\vskip 8mm
\section{The proofs of Theorems~\ref{thm:1.3} and Theorem~\ref{thm:1.4}}\label{sec:geometric-embedding}
\vskip 8mm

\subsection{The sharp Carleson embedding inequality}
To obtain the sharp constant \(2\pi e\) in Theorem~\ref{thm:1.3}, we begin with a refined kernel testing estimate for measures supported near the unit circle.
\begin{lemma}\label{lem:4.1}
Let \(0<R<1\), and let \(\mu\) be a Carleson measure on \(\mathbb D\) supported on \(E_R=\{z\in\mathbb D:|z|\ge R\}\). Then
\[
\|\mu\|_{\mathrm{Ker}}\le\frac{2\pi}{R}\|\mu\|_{\mathrm{Car}}.
\]
\end{lemma}
\begin{proof}
 The case \(\lambda=0\) follows from
\(\mu(\mathbb D)\le2\pi\|\mu\|_{\mathrm{Car}}\). Fix \(\lambda=re^{i\theta}\ne0\), and write \(z=\rho e^{i(\theta+t)}\).
The same argument as in \eqref{eq:8} gives, for \(0<h<2\pi\), 
\begin{equation}\label{eq:26}
F_{R}(h):=\sup_{z\in E_R\setminus S_\lambda(h)}|k_\lambda(z)|^2=\frac{1-r^2}{\displaystyle\min_{R\le\rho\le1}|1-r\rho e^{ih/2}|^2}\le \frac1R P_r(h/2),
\end{equation}
where the inequality follows from
\[
|1-r\rho e^{ih/2}|^2-\rho|1-re^{ih/2}|^2=(1-\rho)(1-r^2\rho)\ge0.
\]
Since \(\mu\) is supported on \(E_R\), we can apply the same argument
as in the proof of Theorem~\ref{thm:2.4}, using Fubini's theorem and
integration by parts with this choice of \(F_R\). Together with \eqref{eq:26}, this gives
\[
\begin{aligned}
\int_{\mathbb D}|k_\lambda(z)|^2\,d\mu(z)
&=\int_{E_R}|k_\lambda(z)|^2\,d\mu(z)\\
&\le \|\mu\|_{\mathrm{Car}}\int_0^{2\pi}\sup_{z\in E_R\setminus S_\lambda(h)}|k_\lambda(z)|^2\,dh\\
&\le \frac{\|\mu\|_{\mathrm{Car}}}{R}\int_0^{2\pi}P_r(h/2)\,dh\\
&=\frac{2\pi}{R}\|\mu\|_{\mathrm{Car}}.
\end{aligned}
\]
Taking the supremum over \(\lambda\in\mathbb{D}\) completes the proof.
\end{proof}

For measures supported away from the origin, the following construction moves the support towards the unit circle without increasing the Carleson norm.
For \(n\ge1\),  define
\[
\psi_{n,j}(z)=|z|^{1/n} \exp\!\left(\frac{i(\arg z+2\pi j)}n\right), \qquad j=0,\ldots,n-1,
\]
where \(0\le\arg z<2\pi\) for \(z\ne0\), and \(\psi_{n,j}(0)=0\). For a given finite positive Borel measure \(\mu\) on \(\mathbb D\), define the  measure
\begin{equation}\label{eq:27}
\mu_n=\frac1n\sum_{j=0}^{n-1}(\psi_{n,j})_*\mu,
\end{equation}
where \((\psi_{n,j})_*\mu(E)=\mu(\psi_{n,j}^{-1}(E))\) for every Borel set \(E\subset\mathbb{D}\).

\begin{lemma}\label{lem:4.2}
If \(\mu\) is a Carleson measure on \(\mathbb D\), then for each \(n\ge1\), the measure \(\mu_n\) defined by \eqref{eq:27} satisfies
\begin{equation}\label{eq:28}
\|\mu_n\|_{\mathrm{Car}}\le\|\mu\|_{\mathrm{Car}}.
\end{equation}
\end{lemma}
\begin{proof}
Fix \(n\geq1,\)  and let \(\phi_n(z)=z^n\). For \(z\ne0\), the points \(\psi_{n,j}(z)\), \(j=0,\ldots,n-1\),  are distinct and satisfy \(\phi_n(\psi_{n,j}(z))=z\).
If \(E\subset\mathbb D\) is a Borel set such that \(\phi_n\) is injective on \(E\), then
\begin{equation}\label{eq:29}
\sum_{j=0}^{n-1}\chi_E(\psi_{n,j}(z))=\chi_{\phi_n(E)}(z), \qquad z\ne0.
\end{equation}

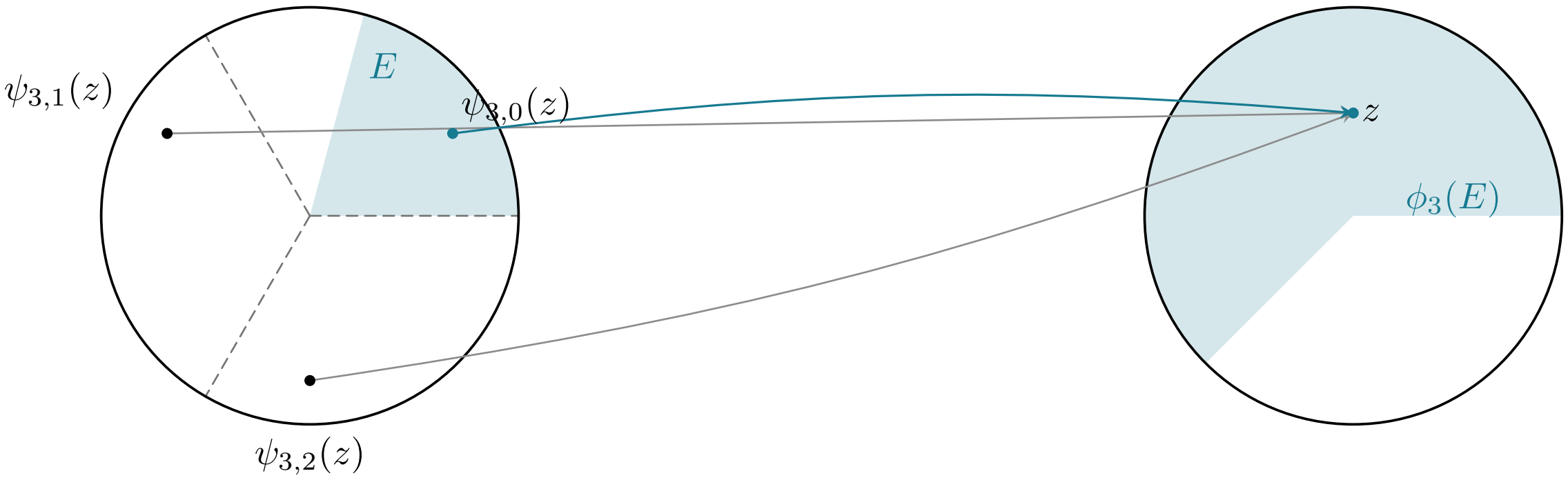
\begin{figure}[!ht]
\centering
\definecolor{figureaccent}{RGB}{22,122,145}
\begin{tikzpicture}[scale=2, >=stealth, line cap=round, line join=round,
    line width=0.6pt, every node/.style={font=\small, inner sep=2pt}]
  \fill[figureaccent!18]
    (0,0)--(1,0) arc (0:75:1)--cycle;

  \foreach \angle in {0,120,240}{
    \draw[draw=black!55,densely dashed,line width=0.5pt]
      (0,0)--(\angle:1);
  }

  \draw[draw=black,line width=0.7pt] (0,0) circle (1);
  \node[figureaccent] at (0.35,0.72) {\(E\)};

  \fill[figureaccent!18]
    (5,0)--(6,0) arc (0:225:1)--cycle;
  \draw[draw=black,line width=0.7pt] (5,0) circle (1);
  \node[figureaccent] at (5.48,0.08) {\(\phi_3(E)\)};

  \coordinate (z0) at (30:0.79);
  \coordinate (z1) at (150:0.79);
  \coordinate (z2) at (270:0.79);
  \coordinate (z) at (5,0.493039);

  \draw[->,draw=black!45,line width=0.5pt] (z1)--(z);
  \draw[->,draw=black!45,line width=0.5pt] (z2) to[bend right=6] (z);
  \draw[->,figureaccent] (z0) to[bend left=6] (z);

  \node[circle,draw=none,fill=black,inner sep=0pt,minimum size=3pt,fill=figureaccent] at (z0) {};
  \node[circle,draw=none,fill=black,inner sep=0pt,minimum size=3pt] at (z1) {};
  \node[circle,draw=none,fill=black,inner sep=0pt,minimum size=3pt] at (z2) {};
  \node[circle,draw=none,fill=black,inner sep=0pt,minimum size=3pt,fill=figureaccent] at (z) {};

  \node[above right] at (z0) {\(\psi_{3,0}(z)\)};
  \node[above left,xshift=-12pt,yshift=4pt] at (z1) {\(\psi_{3,1}(z)\)};
  \node[below,yshift=-13pt] at (z2) {\(\psi_{3,2}(z)\)};
  \node[right] at (z) {\(z\)};

\end{tikzpicture}

\caption{\(\phi_3(z)=z^3\).}
\label{fig:root-counting}
\end{figure}

Let \(I\subset\mathbb T\) be an arc with \(|I|<2\pi\). Choose \(m=1\) if \(n|I|<1\), \(m=\lfloor n|I|\rfloor\) if \(|I|<1\le n|I|\), and \(m=n\) if \(|I|\ge1\). Divide \(I\) into \(m\) equal subarcs \(I_1,\ldots,I_m\). Then
\[
\min\{n|I|,1\}\le n|I_k|<2\pi, \qquad k=1,\ldots,m.
\]
Let
\(
E_k=\{re^{i\theta}\in S(I):e^{i\theta}\in I_k\}.
\)
For \(re^{i\theta}\in E_k\), we have \(e^{in\theta}\in\phi_n(I_k)\) and
\[
1-r^n\le\min\{n|I|,1\}\le n|I_k|=|\phi_n(I_k)|.
\]
Hence \(\phi_n(E_k)\subset S(\phi_n(I_k)).\)
Since \(S(I)=\bigcup_{k=1}^mE_k\) and \(\phi_n\) is injective on each \(E_k\), the preceding identity \eqref{eq:29} gives
\[
\sum_{j=0}^{n-1}\chi_{S(I)}(\psi_{n,j}(z)) \le\sum_{k=1}^{m}\chi_{S(\phi_n(I_k))}(z).
\]
This inequality also holds at \(z=0\): if \(|I|<1\), the left-hand side vanishes; if \(|I|\geq1\), then \(m=n\) and both sides equal \(n\). Therefore, 
\[
\begin{aligned}
\mu_n(S(I))
&=\frac1n\int_{\mathbb D} \sum_{j=0}^{n-1}\chi_{S(I)}(\psi_{n,j}(z))\,d\mu(z)\\
&\le\frac1n\sum_{k=1}^{m}\mu(S(\phi_n(I_k)))\\
&\le\frac{\|\mu\|_{\mathrm{Car}}}{n} \sum_{k=1}^{m}|\phi_n(I_k)|\\
&=\|\mu\|_{\mathrm{Car}}|I|.
\end{aligned}
\]
Since \(\mu_n(\mathbb D)=\mu(\mathbb D)\), the same estimate holds for \(I=\mathbb T\). Taking the supremum over \(I\) completes the proof.
\end{proof}

\begin{proof}[Proof of Theorem~\ref{thm:1.3}]
First suppose that \(\mu\) is supported away from the origin, so that \(\mu(\mathbb D\setminus E_R)=0\) for some \(0<R<1\), where
 \(E_R=\{z\in\mathbb D:|z|\ge R\}\).
For each \(n\ge1\), let \(\phi_n(z)=z^n\) and
let \(\mu_n\) be defined by \eqref{eq:27}. 
Since \(|\psi_{n,j}(z)|=|z|^{1/n}\), we have
\[
\begin{aligned}
\mu_n(\mathbb D\setminus E_{R^{1/n}})
&=\frac1n\sum_{j=0}^{n-1} \mu\bigl(\psi_{n,j}^{-1}(\mathbb D\setminus E_{R^{1/n}})\bigr)\\
&=\mu(\mathbb D\setminus E_R)=0.
\end{aligned}
\]
Thus, \(\mu_n\) is supported on \(E_{R^{1/n}}\).
For \(f\in H^2\), Theorem~\ref{thm:1.1}, Lemmas~\ref{lem:4.1} and \ref{lem:4.2} give, 
\[
\begin{aligned}
\int_{\mathbb D}|f(z)|^2\,d\mu(z)
&=\frac1n\sum_{j=0}^{n-1}\int_{\mathbb D}|f(\phi_n(\psi_{n,j}(z)))|^2\,d\mu(z)\\
&=\int_{\mathbb D}|f\circ\phi_n(z)|^2\,d\mu_n(z)\\
&\le e\left(\sup_{\lambda\in\mathbb D}\int_{\mathbb D}|k_\lambda(z)|^2\,d\mu_n(z)\right)\|f\circ\phi_n\|_{H^2}^{2}\\
&\le 2\pi e\,R^{-1/n}\|\mu\|_{\mathrm{Car}}\|f\|_{H^2}^{2},
\end{aligned}
\]
where we used \(\|f\circ\phi_n\|_{H^2}=\|f\|_{H^2}\). Letting \(n\to\infty\) proves the upper bound in this case.

For a general Carleson measure \(\mu\), let
\(
\mu_R=\chi_{\{R\le|z|<1\}}\mu+\mu(\{0\})\delta_R.
\)
Then  \(\mu_{R}\) is supported on \(E_{R}\). We claim that
\[
\|\mu_R\|_{\mathrm{Car}} \le \frac{\|\mu\|_{\mathrm{Car}}}{1-R}.
\]
Indeed, let \(I\subset\mathbb T\) be an arc. If \(|I|<1-R\) or \(|I|\ge1\), then
\(\mu_R(S(I))\le\mu(S(I))\); if \(1-R\le|I|<1\), choose arc \(J\supset I\) with \(|J|=1\). Then 
\[
\mu_R(S(I))\le\mu(S(J))\le\|\mu\|_{\mathrm{Car}}|J|\le\frac{\|\mu\|_{\mathrm{Car}}}{1-R}|I|.
\]
Applying the preceding case to \(\mu_R\) and letting \(R\rightarrow0\), we obtain, by the monotone convergence theorem and  the continuity of \(f\) at the origin,
\[
\begin{aligned}
\int_{\mathbb D}|f(z)|^2\,d\mu(z)
&=\int_{\mathbb{D}\backslash\{0\}}|f(z)|^2\,d\mu(z)+\mu(\{0\})|f(0)|^2\\
&=\lim_{R\rightarrow0}\int_{\mathbb D}|f(z)|^2\,d\mu_R(z)\\
&\leq 2\pi e\,\|\mu\|_{\mathrm{Car}}\|f\|_{H^2}^2.
\end{aligned}
\]

To prove sharpness, fix \(0<q,\eta<1\) and take \(\mu_{\mathcal A}\) and \(F\) from the sharpness construction for Theorem~\ref{thm:1.1}. For arc \(I\subset\mathbb T\),
\[
\begin{aligned}
\mu_{\mathcal A}(S(I))
&=\sum_{j=1}^{\infty}\int_{A_j} \chi_{S(I)}(r_je^{i\theta})\,dm(e^{i\theta})\\
&\le \sum_{j=1}^{\infty}m(A_j\cap I)\\
&=\frac{|I|}{2\pi}.
\end{aligned}
\]
Since \(\mu_{\mathcal A}(\mathbb D)=1\), equality holds for \(I=\mathbb T\), and hence \(\|\mu_{\mathcal A}\|_{\mathrm{Car}}=(2\pi)^{-1}\). By \eqref{eq:24},
\[
\displaystyle\int_{\mathbb D}|F(z)|^2\,d\mu_{\mathcal A}(z)   \ge 2\pi e^{q-\eta}\|\mu_{\mathcal A}\|_{\mathrm{Car}}\|F\|_{H^2}^2.
\]
Letting \(\eta\to0^+\) and then \(q\to1^-\) proves that the constant \(2\pi e\) is sharp.
\end{proof}

\begin{remark}\label{rem:4.3}
Note that Theorem~\ref{thm:1.3} holds for all \(0<p<\infty\), with the same sharp constant.
Indeed, for \(0\ne f\in H^p\), write \(f=IO\) by inner--outer factorization and set \(g=O^{p/2}\). Then \(g\in H^2\), \(|f|^p\le |g|^2\), and \(\|g\|_{H^2}^2=\|f\|_{H^p}^p\). Applying Theorem~\ref{thm:1.3} to \(g\) gives
\[
\int_{\mathbb D}|f|^p\,d\mu \le \int_{\mathbb D}|g|^2\,d\mu \le 2\pi e\|\mu\|_{\mathrm{Car}}\|f\|_{H^p}^p.
\]
Sharpness follows by replacing \(F\) in the preceding construction with \(F^{2/p}\).
\end{remark}

\subsection{Application to the radial maximal operator} We now apply Theorem~\ref{thm:1.3} to obtain the exact norm \(e^{1/p}\) of the radial maximal operator from \(H^p\) to \(L^p(\mathbb T)\) for every \(0<p<\infty\).
\begin{proof}[Proof of Theorem~\ref{thm:1.4}]
Fix \(0<p<\infty\) and \(f\in H^p\). Let \(\{q_j\}_{j\ge1}\) enumerate \(\mathbb Q\cap(0,1)\). For each integer \(M\ge1\), let \(\rho_M(e^{it})=q_j\), where \(j\) is the least index at which \(\max_{1\le k\le M}|f(q_ke^{it})|\) is attained. 
For \(1\le j\le M\),
\[
\begin{aligned}
\{e^{it}\in\mathbb T:\rho_M(e^{it})=q_j\}
={}&
\bigcap_{1\le k<j}
\{e^{it}\in\mathbb T:|f(q_ke^{it})|<|f(q_je^{it})|\}\\
&\cap
\bigcap_{j<k\le M}
\{e^{it}\in\mathbb T:|f(q_ke^{it})|\le |f(q_je^{it})|\}.
\end{aligned}
\]
Each set on the right is measurable by continuity. Since \(\rho_M\) takes only finitely many values, for every open set \(U\subset(0,1)\),
\[
\rho_M^{-1}(U)
=\bigcup_{\substack{1\le j\le M\\q_j\in U}}\{\rho_M=q_j\}
\]
is a finite union of  measurable sets. Hence \(\rho_M\) is measurable.
Let \(\varphi_M(e^{it})=\rho_M(e^{it})e^{it}\) and define \(\mu_M=(\varphi_M)_*m\). For every arc \(I\subset\mathbb T\),
\[
\begin{aligned}
\mu_M(S(I))
&=\int_{\mathbb T}\chi_{S(I)}\bigl(\rho_M(e^{it})e^{it}\bigr)\,dm(e^{it})\\
&\le\int_{\mathbb T}\chi_I(e^{it})\,dm(e^{it})\\
&=\frac{|I|}{2\pi}.
\end{aligned}
\]
Hence \(\|\mu_M\|_{\mathrm{Car}}\le(2\pi)^{-1}\).
By the continuity of \(f\), the density of \(\{q_j\}\) in \((0,1)\), Fatou's lemma, and Remark~\ref{rem:4.3},
\[
\begin{aligned}
\int_{\mathbb T}\bigl(M_{\mathrm{rad}}f(e^{it})\bigr)^p\,dm(e^{it})
&\le \liminf_{M\to\infty}
\int_{\mathbb T}\max_{1\le j\le M}|f(q_je^{it})|^p\,dm(e^{it})\\
&=\liminf_{M\to\infty}
\int_{\mathbb D}|f(z)|^p\,d\mu_M(z)\\
&\le e\|f\|_{H^p}^p.
\end{aligned}
\]
This proves the upper bound.

To prove sharpness, fix \(0<q,\eta<1\) and take
\(\mu_{\mathcal A}\) and \(F\) from the sharpness construction for
Theorem~\ref{thm:1.1}.
Since \(F\) is zero-free, we may define \(f=F^{2/p}\), so that
\(|f|^p=|F|^2\) and \(\|f\|_{H^p}^p=\|F\|_{H^2}^2.\)
Using \eqref{eq:24}, we obtain
\[
\begin{aligned}
\|M_{\mathrm{rad}}f\|_{L^p(\mathbb T)}^p
&=\sum_{j=1}^{\infty}\int_{A_j}\sup_{0<r<1}|F(re^{i\theta})|^2\,dm(e^{i\theta})\\
&\ge\sum_{j=1}^{\infty}\int_{A_j}|F(r_je^{i\theta})|^2\,dm(e^{i\theta})\\
&=\int_{\mathbb D}|F(z)|^2\,d\mu_{\mathcal A}(z)\\
&\ge e^{q-\eta}\|f\|_{H^p}^p.
\end{aligned}
\]
Letting \(\eta\to0^+\) and then \(q\to1^-\) proves sharpness.
\end{proof}

\vskip 8mm
\section{The sharp form of Uchiyama's lemma}\label{sec:uchiyama}
\vskip 8mm

\subsection{Some facts from potential theory}
A function \(f:\mathbb D\to[-\infty,\infty)\) is said to be subharmonic on \(\mathbb D\) if \(f\) is upper semicontinuous and satisfies
\begin{equation}\label{eq:30}
f(z)\leq\int_{\mathbb T}f(z+re^{it})\,dm(e^{it})
\end{equation}
for all \(z\in\mathbb D\) and \(0<r<1-|z|\).
In the case of \(C^2\)-functions there is a simple criterion 
of subharmonicity deduced from Green's formula: 
A function \(u\in C^2(\mathbb{D})\) is subharmonic if and only if 
\(\Delta u\geq 0\) on \(\mathbb{D}\). Finite sums and finite maxima of subharmonic functions are subharmonic.

Let \(C_c^2(\mathbb D)\) denote the set of all \(C^2\)-functions with compact support in \(\mathbb D\). 
The Riesz measure theorem states that if \(\varphi\not\equiv-\infty\) is subharmonic on \(\mathbb D\), then
there exists a unique positive Borel measure \(\mu_\varphi\) on \(\mathbb D\) such that
\[
\int_{\mathbb D}h\,d\mu_\varphi=\int_{\mathbb D}\varphi\Delta h\,dA,\qquad h\in C_c^2(\mathbb D).
\]
The measure \(\mu_\varphi\) is called the Riesz measure of \(\varphi\).
For the basic properties of subharmonic functions and
their Riesz measures, see Hayman and
Kennedy \cite{HaymanKennedy} and Pavlovi\'c~\cite{Pavlovic}.
Some standard examples are listed below. 
\begin{center}
\renewcommand{\arraystretch}{1.5}
\begin{tabular}{ll}
\hline
Subharmonic function \(\varphi\) & Riesz measure \(d\mu_\varphi\)\\
\hline
\(\varphi\in C^2(\mathbb D)\) & \((\Delta\varphi)\,dA\)\\
Harmonic function \(u\) & \(0\)\\
\(|f|^2\), \(f\) analytic on \(\mathbb D\) & \(4|f'|^2\,dA\)\\
\(\log|z-a|\), \(a\in\mathbb D\) & \(2\pi\,\delta_a\)\\
\(\max\{\log|z|,\log r\}\), \(0<r<1\)
& \(r^{-1}\,ds\big|_{\{|z|=r\}}\)\\
\hline
\end{tabular}
\end{center}     

One version of the classical Riesz decomposition theorem can be stated as follows.
If \(\varphi\not\equiv-\infty\) is subharmonic on \(\mathbb D\) and has a harmonic majorant on \(\mathbb D\), then
\[
\varphi(w)=H_\varphi(w)-\frac{1}{2\pi} \int_{\mathbb D} \log\left|\frac{1-\overline wz}{w-z}\right| \,d\mu_\varphi(z),
\]
where \(H_\varphi\) is the least harmonic majorant of \(\varphi\) on \(\mathbb D\); (see Ransford \cite{Ransford}).

We shall also use the following change-of-variables formula
for Riesz measures; (cf.~\cite{Pavlovic}).
Let \(\phi:\mathbb D\to\mathbb D\) be a nonconstant holomorphic map and let \(\varphi\) be a bounded subharmonic function on \(\mathbb D\). Then
\[
\int_{\mathbb D}h(z)\,d\mu_{\varphi\circ\phi}(z)=\int_{\mathbb D}\sum_{\phi(z)=w}h(z)\,d\mu_\varphi(w)
\]
for every nonnegative Borel function \(h\), where the preimages are counted with multiplicity.

\subsection{Proof of Theorem 1.5}
We use the following lemma in the sharpness argument for Theorem~\ref{thm:1.5}.
\begin{lemma}\label{lem:5.1}
For a measurable function \(r:\mathbb T\to(0,1)\), there exists a family of subharmonic functions \(\{\varphi_{r,\delta}\}_{0<\delta<1}\subset C^\infty(\mathbb D)\)  such that
\begin{equation}\label{eq:31}
\begin{aligned}
\liminf_{\delta\to0}\frac1{2\pi} \int_{\mathbb D}|f(z)|^2\log\frac1{|z|} \,d\mu_{\varphi_{r,\delta}}(z) \ge \int_{\mathbb T}r(e^{it}) |f(r(e^{it})e^{it})|^2\,dm(e^{it})
\end{aligned}
\end{equation}
for all \(f\in H^2\), where \(\mu_{\varphi_{r,\delta}}\) is the Riesz measure of \(\varphi_{r,\delta}\).
\end{lemma}

\begin{proof}
For \(t\in[0,2\pi)\),  consider the superlevel set
\[
D_t=\left\{z\in\mathbb D:P_{z}(e^{it})>\frac{r(e^{it})}{1-r(e^{it})}\right\},
\]
where \(P_z(e^{it})=(1-|z|^2)/|e^{it}-z|^2\) for \(e^{it}\in\mathbb T\). The set \(D_t\) is the disc centered at \(r(e^{it})e^{it}\) with radius \(1-r(e^{it})\).  Let \(\gamma\) parametrize \(\partial D_t\setminus\{e^{it}\}\). Since \(P_{\gamma(s)}(e^{it})=r(e^{it})/(1-r(e^{it}))\), we have
\[
0=\frac{d}{ds}P_{\gamma(s)}(e^{it}) =\nabla P_{\gamma(s)}(e^{it})\cdot\gamma'(s).
\]
The unit tangent at \(z=\gamma(s)\) is \(\boldsymbol{\tau}(z)=\gamma'(s)/|\gamma'(s)|\). Hence, for \(z\in\partial D_t\setminus\{e^{it}\}\), we have \(\nabla P_z(e^{it})\perp\boldsymbol{\tau}(z)\), and the gradient points into \(D_t\). Thus,
\[
-\frac{\partial P_z(e^{it})}{\partial \mathbf{n}} =|\nabla P_z(e^{it})| =\frac{2}{|e^{it}-z|^2}, \qquad z\in\partial D_t\setminus\{e^{it}\},
\]
where \(\mathbf{n}\) is the outward unit normal to \(\partial D_t\).
\begin{figure}[htbp]
\centering
\begin{tikzpicture}[
    scale=2.6,
    line cap=round,
    line join=round,
    every node/.style={font=\small}
]

\def\r{0.60}  
\def\del{0.25}
\def\ang{28}

\coordinate (O) at (0,0);
\coordinate (C) at (\ang:\r);
\coordinate (Z) at (\ang:1);

\begin{scope}
    \clip (C) circle[radius={1-\r}];
    \fill[blue!10,even odd rule]
        (-1.4,-1.4) rectangle (1.4,1.4)
        (Z) circle[radius=\del];
    \fill[orange!22]
        (Z) circle[radius=\del];
\end{scope}

\draw[black!80,thick]
    (O) circle[radius=1];
\draw[blue!65!black,thick]
    (C) circle[radius={1-\r}];
\draw[orange!80!black,thick,dashed]
    (Z) circle[radius=\del];

\draw[black!45,densely dashed] (O)--(Z);

\fill (O) circle[radius=.65pt]
    node[below left] {\(0\)};

\fill[blue!65!black] (C) circle[radius=.75pt]
    node[below right,inner sep=3pt] {\(r(e^{it})e^{it}\)};

\fill (Z) circle[radius=.8pt]
    node[below right,inner sep=3pt,xshift=2pt,yshift=5pt]
    {\(e^{it}\)};

\def\normalang{115}
\pgfmathsetmacro{\tangentang}{\normalang-90}
\pgfmathsetmacro{\gradientang}{\normalang+180}
\coordinate (T) at ($(C)+(\normalang:{1-\r})$);

\draw[->,thick]
    (T)--++(\tangentang:.32)
    node[above,inner sep=2pt,yshift=3pt] {\(\boldsymbol{\tau}(z)\)};

\draw[->,thick]
    (T)--++(\normalang:.38)
    node[above,inner sep=2pt,yshift=4pt] {\(\mathbf{n}\)};

\draw[->,thick,red!70!black]
    (T)--++(\gradientang:.23);

\node[red!70!black,anchor=east,inner sep=2pt]
    at ($(T)+(-.25,-.17)$) {\(\nabla P_z(e^{it})\)};

\draw[thin]
    ($(T)+(\tangentang:.065)$)
    -- ($(T)+(\tangentang:.065)+(\gradientang:.065)$)
    -- ($(T)+(\gradientang:.065)$);

\fill (T) circle[radius=.75pt]
    node[left,inner sep=2pt,xshift=-5pt,yshift=1pt] {\(z\)};

\draw[orange!80!black,thin]
    ($(Z)+(65:\del)$)--++(.23,.18)
    node[above,inner sep=2pt] {\(B(e^{it},\varepsilon)\)};

\draw[blue!65!black,thin]
    (.56,-.06)--(.74,-.54)--(.91,-.54)
    node[right,inner sep=3pt]
    {\(D_t\setminus\overline{B(e^{it},\varepsilon)}\)};

\end{tikzpicture}
\caption{The domain of integration in Green's formula.}
\label{fig:green-domain}
\end{figure}
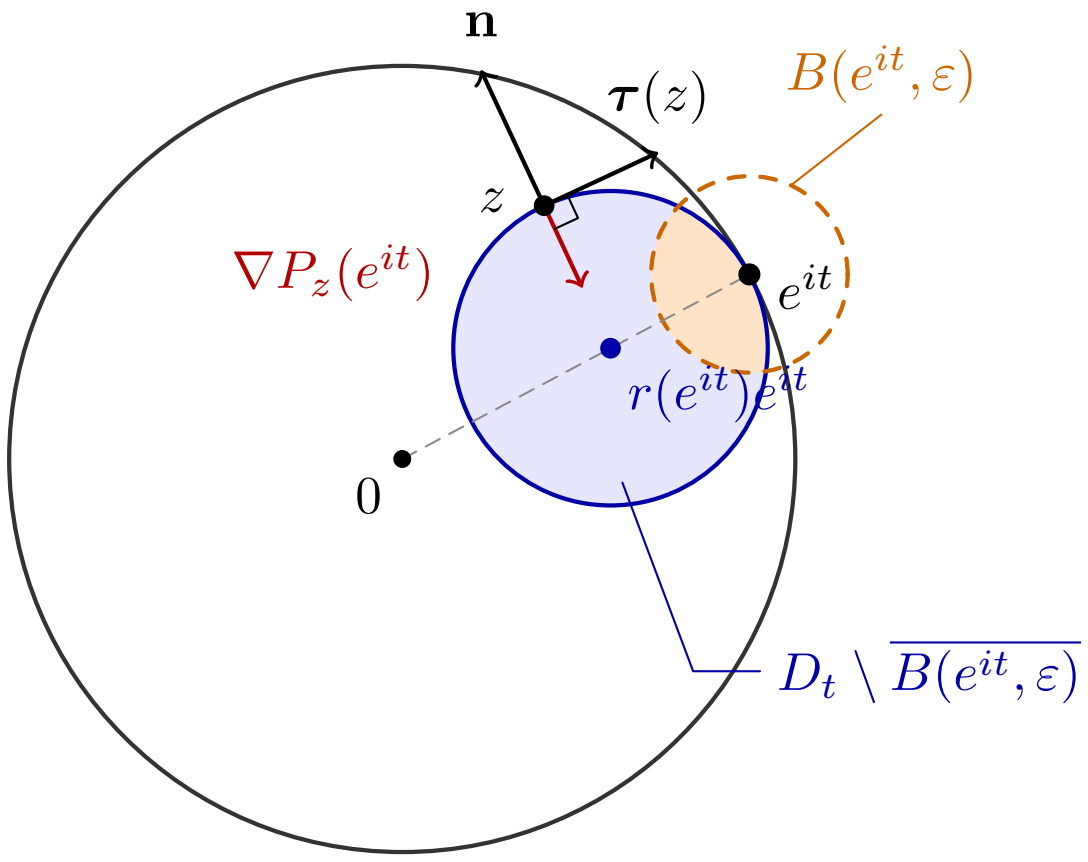

Let
\[
\varphi_t(z)=\left(P_z(e^{it})-\frac{r(e^{it})}{1-r(e^{it})}\right)\chi_{D_t}(z).
\]
For \(h\in C_c^2(\mathbb D)\), choose \(\varepsilon>0\) such that
\(\overline{B(e^{it},\varepsilon)}\cap\operatorname{supp}h=\varnothing\),
where \(B(e^{it},\varepsilon)\) denotes the Euclidean disk centered at
\(e^{it}\) with radius \(\varepsilon\).
Since \(h\) and \(\Delta h\) vanish on \(\overline{B(e^{it},\varepsilon)}\),
Green's formula and the above identity for the normal derivative give
\begin{equation}\label{eq:32}
\begin{aligned}
\int_{\mathbb D}\varphi_t\Delta h\,dA
&=\int_{D_t\setminus\overline{B(e^{it},\varepsilon)}}\left(P_z(e^{it})-\frac{r(e^{it})}{1-r(e^{it})}\right)\Delta h(z)\,dA(z)\\
&=-\int_{\partial D_t}h(z)\frac{\partial P_z(e^{it})}{\partial \mathbf{n}}\,ds(z)\\
&=2\int_{\partial D_t}\frac{h(z)}{|e^{it}-z|^2}\,ds(z).
\end{aligned}
\end{equation}
For each \(t\), the function \(\varphi_t(z)=\max\{P_z(e^{it})-\frac{r(e^{it})}{1-r(e^{it})},0\}\) is subharmonic. The function
\[
\varphi_r(z)=\int_{\mathbb T}\varphi_t(z)\,dm(e^{it})-1
\]
is also subharmonic. Let \(\mu_{\varphi_r}\) denote its Riesz measure. Integrating \eqref{eq:32} with respect to \(m\)  and using \(\int_{\mathbb D}\Delta h\,dA=0\), we obtain
\begin{equation}\label{eq:33}
\int_{\mathbb D}h\,d\mu_{\varphi_{r}} =\int_{\mathbb D}\varphi_{r}\,\Delta h\,dA =2\int_{\mathbb T}\int_{\partial D_t} \frac{h(z)}{|e^{it}-z|^2}\,ds(z)\,dm(e^{it}).
\end{equation}
For \(0<\delta<1\), define a smooth approximation of \(\varphi_r\) by
\[
\varphi_{r,\delta}(z) =(\varphi_r*\eta_\delta)((1-\delta)z),
\]
where \(\eta_\delta(z)=\delta^{-2}\eta(z/\delta)\) with \(0\leq\eta\in C_c^\infty(\mathbb D)\), and \(\int_{\mathbb D}\eta\,dA=1\). 
Since \(0\le\varphi_t(z)\le P_z(e^{it})\), we have \(-1\le\varphi_r\le0\) , and hence \(-1\leq\varphi_{r,\delta}\leq0\). By the standard properties of mollification (see the proof
of~\cite[Theorem~4.1.15]{Pavlovic}), \(\varphi_{r,\delta}\) is smooth and subharmonic, with Riesz measure \(d\mu_{\varphi_{r,\delta}}=\Delta\varphi_{r,\delta}\,dA\). By continuity and dominated convergence, \(\varphi_{r,\delta}\to\varphi_r\) in \(L^1(\mathbb D)\). Hence, for \(h\in C_c^\infty(\mathbb D)\),
\begin{equation}\label{eq:34}
\begin{aligned}
\lim_{\delta\to0}\int_{\mathbb D}h\,d\mu_{\varphi_{r,\delta}}
&=\lim_{\delta\to0}\int_{\mathbb D}\varphi_{r,\delta}\Delta h\,dA\\
&=\int_{\mathbb D}\varphi_r\Delta h\,dA\\
&=\int_{\mathbb D}h\,d\mu_{\varphi_r}.
\end{aligned}
\end{equation}
Choose cutoff functions \(\chi_n\in C_c^\infty(\mathbb D\setminus\{0\})\), \(n\geq1\), such that \(0\leq\chi_n\leq1\) and \(\chi_n(z)\to1\) for \(z\in\mathbb D\setminus\{0\}\).  For any \(f\in H^2\),  take \(h_n(z)=\chi_n(z)|f(z)|^2\log(1/|z|)\).
By \eqref{eq:33}, \eqref{eq:34}, and Fatou's lemma, we obtain 
\[
\begin{aligned}
\liminf_{\delta\to0}\frac1{2\pi}\int_{\mathbb D}|f(z)|^2\log\frac{1}{|z|}\,d\mu_{\varphi_{r,\delta}}(z)
&\geq\liminf_{n\rightarrow\infty}\frac{1}{2\pi}\int_{\mathbb D}\chi_n(z)|f(z)|^2\log\frac{1}{|z|}d\mu_{\varphi_{r}}(z)\\
&\geq \int_{\mathbb T}\int_{\partial D_t}|f(z)|^2\frac{1-|z|^{2}}{|e^{it}-z|^2}\frac{ds(z)}{2\pi}\,dm(e^{it})\\
&\geq\int_{\mathbb T}\frac{r(e^{it})}{1-r(e^{it})}\int_{\partial D_t}|f(z)|^2\frac{ds(z)}{2\pi}\,dm(e^{it})\\
&\geq\int_{\mathbb T}r(e^{it})\,|f(r(e^{it})e^{it})|^2\,dm(e^{it}).
\end{aligned}
\]
Here we used \(2\log(1/|z|)\geq1-|z|^2\), the identity \(P_z(e^{it})=r(e^{it})/(1-r(e^{it}))\) on \(\partial D_t\setminus\{e^{it}\}\), and the sub-mean value inequality. 
\end{proof}

\begin{proof}[Proof of Theorem~\ref{thm:1.5}]
Let \(d\mu(z)=\frac{1}{4\pi}(1-|z|^2)\,d\mu_\varphi(z).\)
Since \(2\log(1/|z|)\geq1-|z|^2\), the Riesz decomposition and the assumption \(\varphi\le0\) give
\[
\begin{aligned}
\int_{\mathbb D}|k_w(z)|^2\,d\mu(z)
&=\frac{1}{4\pi}\int_{\mathbb D} \left(1-\left|\frac{w-z}{1-\overline wz}\right|^2\right) d\mu_\varphi(z)\\
&\leq\frac{1}{2\pi}\int_{\mathbb D} \log\left|\frac{1-\overline wz}{w-z}\right| d\mu_\varphi(z)\\
&= H_{\varphi}(w)-\varphi(w)\\
&\leq\|\varphi\|_\infty.
\end{aligned}
\]
By Theorem~\ref{thm:1.1},
\begin{equation}\label{eq:35}
\frac{1}{4\pi}\int_{\mathbb D} |f(z)|^2(1-|z|^2)\,d\mu_\varphi(z) \leq e\|\varphi\|_\infty\|f\|_{H^2}^2.
\end{equation}
For each integer \(n\geq1\), let \(\phi_n(z)=z^n\). Using the change-of-variables formula for Riesz measures and then applying \eqref{eq:35} to \(f\circ\phi_n\) and \(\varphi\circ\phi_n\), we obtain
\[
\begin{aligned}
\frac1{2\pi}\int_{\mathbb D} |f(w)|^2\frac{1-|w|^{2/n}}{2/n}\,d\mu_\varphi(w) &=\frac1{4\pi}\int_{\mathbb D} \sum_{\phi_n(z)=w} |f(\phi_n(z))|^2(1-|z|^2)\,d\mu_\varphi(w)\\
&=\frac1{4\pi}\int_{\mathbb D} |f(\phi_n(z))|^2(1-|z|^2)\,d\mu_{\varphi\circ\phi_n}(z)\\
&\le e\|\varphi\|_\infty\|f\|_{H^2}^2.
\end{aligned}
\]
Since \(\frac{1-|w|^{2/n}}{2/n}\to\log\frac1{|w|}\) as \(n\to\infty\), Fatou's lemma gives
\[
\begin{aligned}
\frac1{2\pi}\int_{\mathbb D}|f(w)|^2\log\frac1{|w|}\,d\mu_\varphi(w)\le e\|\varphi\|_\infty\|f\|_{H^2}^2.
\end{aligned}
\]

Fix \(0<\varepsilon<1/2\) and let \(\{q_j\}_{j\ge1}\) enumerate \(\mathbb Q\cap(0,1)\). Choose \(0\neq f\in H^2\) as in Theorem~\ref{thm:1.4} so that, by Fatou's lemma and continuity,
\[
\begin{aligned}
\liminf_{M\to\infty}
\int_{\mathbb T}\max_{1\leq j\leq M}|f(q_je^{it})|^2\,dm(e^{it})
&\geq\int_{\mathbb T}\lim_{M\to\infty}\max_{1\leq j\leq M}|f(q_je^{it})|^2\,dm(e^{it})\\
&=\int_{\mathbb T}\sup_{0<r<1}|f(re^{it})|^2\,dm(e^{it})\\
&>(e-\varepsilon)\|f\|_{H^2}^2.
\end{aligned}
\]
Fix a sufficiently large \(M\) and let \(\rho(e^{it})=q_j\), where \(j\) is the least index at which \(\max_{1\leq k\leq M}|f(q_ke^{it})|\) is attained. As in the proof of Theorem~\ref{thm:1.4}, \(\rho\) is measurable and satisfies
\[
\int_{\mathbb T}|f(\rho(e^{it})e^{it})|^2\,dm(e^{it}) >(e-\varepsilon)\|f\|_{H^2}^2.
\]
Since \(\rho\) takes only finitely many values in \((0,1)\), fix \(N\geq1\) such that \(\rho^{1/N}\geq1-\varepsilon\) on \(\mathbb T\). Let
\(
r_N(e^{it})=\rho(e^{iNt})^{1/N}.
\)
Applying Lemma~\ref{lem:5.1} with \(r=r_{N}\) and \(F(z)=f(z^N)\), we obtain a family of subharmonic functions \(\varphi_{r_N,\delta}\in C^\infty(\mathbb D)\),  \(0<\delta<1\), such that
\[
\begin{aligned}
\liminf_{\delta\to0}\frac{1}{2\pi}\int_{\mathbb D}|F(z)|^2\log\frac1{|z|}\,d\mu_{\varphi_{r_N,\delta}}(z)
&\geq\int_{\mathbb T}\rho(e^{iNt})^{1/N}|f(\rho(e^{iNt})e^{iNt})|^2\,dm(e^{it})\\
&=\int_{\mathbb T}\rho(e^{it})^{1/N}|f(\rho(e^{it})e^{it})|^2\,dm(e^{it})\\
&>(1-\varepsilon)(e-\varepsilon)\|F\|_{H^2}^2.
\end{aligned}
\]
The last inequality follows from \(\|F\|_{H^2}=\|f\|_{H^2}\). Since \(-1\leq\varphi_{r_N,\delta}\leq0\), we have \(\|\varphi_{r_N,\delta}\|_\infty\leq1\). Thus, for sufficiently small \(\delta_0>0\), the Riesz measure \(\mu_\psi\) of \(\psi=\varphi_{r_N,\delta_0}\) satisfies
\[
\frac{1}{2\pi}\int_{\mathbb D}
|F(z)|^2\log\frac1{|z|}\,d\mu_\psi(z)
>(1-\varepsilon)(e-\varepsilon)
\|\psi\|_\infty\|F\|_{H^2}^2.
\]
Letting \(\varepsilon\to0\) proves sharpness.

\end{proof}

Since \(d\mu_\varphi=\Delta\varphi\,dA\) for \(\varphi\in C^2(\mathbb D)\), Theorem~\ref{thm:1.5} and the preceding sharpness construction yield the following sharp form of Uchiyama's lemma.

\begin{corollary}\label{cor:5.2}
Let \(\varphi\in C^2(\mathbb D)\) be a bounded nonpositive subharmonic function. Then
\[
\frac{1}{2\pi}\int_{\mathbb D} |f(z)|^2\Delta\varphi(z)\log\frac{1}{|z|} \,dA(z) \leq e\|\varphi\|_\infty\|f\|_{H^2}^2
\]
holds for all \(f\in H^2\). Moreover, the constant \(e\) is sharp.
\end{corollary}

\vskip 8mm
\section{Application to interpolation}\label{sec:interpolation}
\vskip 8mm

Theorem~\ref{thm:1.1} also gives an estimate for the \(H^\infty\) interpolation constant. Let \(\Lambda=\{\lambda_j\}\subset\mathbb{D}\) be a finite or infinite \(H^\infty\) interpolating sequence, with separation constant
\begin{equation}\label{eq:36}
\delta=\inf_j\prod_{k\ne j}\rho(\lambda_j,\lambda_k)>0.
\end{equation}
Its interpolation constant \(M_\infty(\Lambda)\) is the least \(C\) such that every \(a\in\ell^\infty\) admits \(f\in H^\infty\) with \(f(\lambda_j)=a_j\) and \(\|f\|_\infty\le C\|a\|_{\ell^\infty}\).

Nikolskii \cite{Nikolskii1986} obtained the estimate \(C=32\delta^{-1}(1+2\log\delta^{-1})\). The factor \(32\) was subsequently reduced to \(2e\)  by Havin \cite{Koosis1998} and by Nicolau, Ortega-Cerdà, and Seip \cite{NicolauOrtegaCerdaSeip2004}.
Following the argument of Petermichl, Treil, and Wick~\cite{PTW07}, but using Theorem~\ref{thm:1.1} in place of their reproducing kernel estimate, we reduce the factor \(2e\) to \(e\).
Indeed, let \(G=(\langle k_{\lambda_i},k_{\lambda_j}\rangle_{H^{2}})_{i,j}\) be the Gram matrix of the normalized reproducing kernels.
By  \cite[equation (2.1) and Proposition~2.1]{GorkinMcCarthyPottWick2014}, we have 
\[
M_\infty(\Lambda)\le\frac{\|G\|}{\delta}.
\]
Nikolskii  \cite[p.~155]{Nikolskii1986} also showed  that if the sequence \(\{\lambda_{j}\}^{\infty}_{j=1}\) satisfies the separation condition \eqref{eq:36}, 
then  the measure \(\mu_\Lambda=\sum_j(1-|\lambda_j|^2)\delta_{\lambda_j}\) 
satisfies
\[
\sup_{\lambda\in\operatorname{supp}\mu_\Lambda}\int_{\mathbb D}|k_\lambda|^2\,d\mu_\Lambda\le1+2\log\delta^{-1}.
\]
Applying Theorem~\ref{thm:1.1} to \(\mu_\Lambda\), we obtain
\[
\|G\|=\sup_{\|f\|_{H^2}=1}\int_{\mathbb D}|f|^2\,d\mu_\Lambda\le e\bigl(1+2\log\delta^{-1}\bigr).
\]
Hence, 
\[
M_\infty(\Lambda)\le e\delta^{-1}(1+2\log\delta^{-1}).
\]

\medskip
\noindent\textbf{Conflict of interest.} The authors declare no competing interests.

\smallskip
\noindent\textbf{Data availability.} Data sharing is not applicable to this article because no datasets were generated or analyzed during the current study.

\smallskip
\noindent\textbf{Declaration on the use of generative AI tools.} During the preparation of this work, the authors used an artificial-intelligence tool for language editing, \LaTeX{} formatting and local mathematical reasoning. All mathematical content was written, checked, and approved by the authors, who take full responsibility for the content of the paper.

\end{document}